\documentclass[12pt]{article}

\usepackage[margin=1in]{geometry}
\usepackage{amsmath, amssymb, amsfonts, bm}
\usepackage{amsthm}
\newtheorem{proposition}{Proposition}
\usepackage{booktabs}
\usepackage{threeparttable}
\usepackage{array}
\usepackage{subcaption}
\usepackage{threeparttable}
\usepackage{enumitem}
\usepackage{makecell}
\usepackage{multirow}
\usepackage{mathtools}
\usepackage{graphicx}
\usepackage{xcolor}
\usepackage{float}
\usepackage{longtable}
\usepackage{comment}

\usepackage{algorithm}
\usepackage{algpseudocode} 

\usepackage[utf8]{inputenc}
\usepackage{natbib}
\usepackage{hyperref}

\newcommand{\red}[1]{\textcolor{red}{#1}}
\hypersetup{
    colorlinks=true,
    linkcolor=blue,
    citecolor=blue,
    urlcolor=blue
}

\newcommand{\argmax}{\operatorname*{arg\,max}}
\newcommand{\argmin}{\operatorname*{arg\,min}}

\title{
Dynamic Bid Pricing Approach for Parcel Admission and Capacity Management in Smart Locker Networks
}

\author{
Shahryar Moradi\textsuperscript{*}, Antoine Sauré, and Jonathan Patrick \\
Telfer School of Management, University of Ottawa \\
55 Laurier Avenue East, Ottawa, Ontario, Canada, K1N 6N5 \\
{\small\texttt{moradi@telfer.uottawa.ca},
\texttt{asaure@uottawa.ca},
\texttt{patrick@telfer.uottawa.ca}} \\
\textsuperscript{*}Corresponding author
}

\date{\today}

\begin{document}

\maketitle

\begin{abstract}
Parcel lockers can substantially reduce last-mile delivery costs, but their operational effectiveness depends on how limited, reusable compartment capacity is managed under stochastic demand and uncertain customer pickup behavior. We study a dynamic parcel-locker capacity-management problem in which a delivery company decides which locker-delivery requests to accept, where and when to place accepted parcels, and whether to relocate already placed parcels between compatible compartments within the same locker. Requests differ by service class, parcel size, and customer preference profile (first-choice and backup lockers), and accepted requests must be placed before hard delivery deadlines. We formulate the problem as an infinite-horizon discounted Markov decision process with stochastic pickups. To obtain a scalable solution, we develop a dynamic bid-price policy (DBP) derived from a finite-horizon deterministic fluid relaxation, whose dual values provide state-dependent bid prices that guide admission, placement, and intra-locker relocation. We also develop an approximate linear programming (ALP) approach, using the induced approximate optimal policy (AOP) as a dynamic-programming benchmark and its adjusted action coefficients to design a scalable AOP-inspired heuristic (H-AOP). In a controlled small base instance, DBP outperforms AOP, H-AOP, myopic optimization, and rule-based heuristics, and its profit is within 5.2\% of an upper bound on the profit of any policy. To make the policy transparent to operators, we translate it into if--then rules using shallow decision trees trained on one million simulated operating days, validated by cross-validation, and compared with logistic regression, random forest, and gradient boosting. The rules agree with DBP on 98\%, 93\%, and 99\% of admission, relocation, and placement decisions, respectively, and earn a profit statistically indistinguishable from that of DBP at base demand. Sensitivity analyses show that backup-locker flexibility drives the largest profit gains and that crediting expected future pickups substantially improves conservative heuristics. On a realistically sized urban network inspired by public New York City LockerNYC (GoLocker) operational data, where ALP is computationally intractable, DBP scales effectively and achieves the highest average profit.
\end{abstract}

\section{Introduction}
\label{sec:introduction}

Parcel lockers have become an increasingly important component of last-mile logistics systems. By consolidating deliveries at unattended pickup locations, locker networks can reduce repeated home-delivery attempts, increase delivery density, and provide customers with greater temporal flexibility in parcel collection \citep{dong2023analysis, faugere2017hyperconnected, leung2023spatio}. These benefits are particularly relevant in urban logistics, where e-commerce growth, delivery fragmentation, congestion, and rising service expectations have intensified pressure on last-mile distribution systems \citep{viu2020impact}. However, the operational value of parcel lockers depends critically on how limited compartment capacity is managed over time.

Unlike traditional transportation resources, locker capacity is reusable but occupied for a random duration after delivery. A parcel placed today may remain in a compartment for several days before customer pickup, and some parcels remain uncollected until the end of the pickup window \citep{sethuraman2024amazon, sailer2026dynamic, mancini2025dynamic}. Using a compartment today can therefore reduce the ability to serve future demand, especially when the parcel occupies a scarce or larger-than-needed compartment. This effect is particularly important for medium and large compartments, which are often more limited and less substitutable than small ones \citep{kahr2022determining}. The result is a dynamic capacity-control problem with reusable stochastic resources, hard service commitments, and size-dependent substitution.

This paper studies the dynamic operational problem faced by a delivery company that manages a finite network of parcel lockers. Customer requests arrive over time, and each request is characterized by a service class, a parcel size, and a preference profile over locker locations. The service class determines a hard delivery deadline: once a request is accepted, the company must place the parcel in a compatible locker compartment before the deadline expires. The company earns revenue upon acceptance, but acceptance also creates a future placement obligation. The company also controls the final locker assignment. Customers may express preferences over convenient pickup locations, but the platform or carrier may assign a parcel to a less preferred locker when doing so improves system-wide capacity utilization \citep{tilk2021last, orenstein2019flexible}. We capture this trade-off through preference penalties that allow the operator to balance customer convenience against the value of preserving scarce capacity.

A distinctive feature of our setting is intra-locker relocation. In many locker systems, customers receive a locker address and access code rather than a persistent compartment number. If the operator moves a parcel within the same locker and updates the internal mapping between access code and compartment, the customer-facing pickup location remains unchanged. For example, a small parcel initially placed in a large compartment may later be moved to a smaller compatible compartment, freeing the large compartment for future large-parcel demand. Such relocations are not costless, but they can improve size-specific capacity utilization and reduce avoidable rejections. This form of reconfiguration is absent from most standard parcel-locker assignment models.

We formulate the problem as an infinite-horizon discounted Markov decision process (MDP). The state includes the detailed occupancy of each locker by compartment size, service class, parcel size, and dwell age; the accepted but not-yet-placed orders with their remaining delivery times; and the vector of newly arrived requests. The action consists of admission and rejection decisions, placement decisions for pending parcels, deadline-drop decisions, and intra-locker relocation decisions for already placed parcels. The model accounts for size compatibility, hard delivery deadlines, stochastic pickups, forced removals after the pickup window, holding costs, removal costs, relocation costs, customer-preference penalties, and penalties for accepted orders that cannot be placed by their deadlines.

The exact dynamic program is computationally intractable because of its high-dimensional state and action spaces. The state must track occupancy by locker, compartment size, parcel size, service class, and dwell age, together with pending orders by customer preference and remaining delivery time, and each decision epoch involves an integrated integer problem. Direct value iteration or exact enumeration is therefore possible only for very small instances \citep{powell2007approximate}, which motivates approximations that preserve the economic structure of the problem while remaining scalable.

To address this challenge, we develop a dynamic bid-price policy (DBP) based on a deterministic fluid relaxation of the MDP. The relaxation replaces future stochastic arrivals and pickups by expected values and relaxes integrality over a finite lookahead horizon, following the logic of bid-price control in dynamic resource allocation \citep{talluri1998analysis}. Rather than prescribing a full deterministic plan, it produces state-dependent bid prices for locker-compartment capacity and pending delivery commitments. Such dynamic prices, rather than static ones, are critical for capturing the temporal dynamics of stochastic resource consumption in complex networks \citep{kunnumkal2010computing, balseiro2021dynamic}. Under DBP, requests are accepted when revenue exceeds the preference-adjusted opportunity cost of the required capacity, pending parcels are assigned using bid-price placement costs, and relocations are performed when the value of recovered capacity exceeds the relocation cost.

We also develop an approximate linear programming (ALP) approach as a benchmark and diagnostic tool. The ALP uses the linear programming representation of the discounted MDP and approximates the value function with an affine function of locker occupancy and pending orders. Because the resulting Bellman inequalities are too numerous to enumerate, we solve the ALP using a regularized cutting-plane procedure with a mixed-integer pricing problem. The induced approximate optimal policy (AOP) is computationally feasible only in smaller instances, where we use it as a strong dynamic-programming benchmark. The adjusted action coefficients from the ALP also help interpret the marginal incentives behind effective admission, placement, and relocation decisions.

A practical obstacle to bid-price control is that its inputs are dual prices that operators do not observe. We therefore translate DBP into if--then operating rules. We simulate one million operating days under DBP, train shallow decision trees on observable state information, and validate them by cross-validation and on hold-out data. We compare the trees with logistic regression, random forest, and gradient boosting, and retain the trees because they remain close in accuracy while being directly readable as operating rules. Finally, we simulate the rules as a stand-alone policy to verify that they preserve the profit of DBP.

The numerical experiments show that dynamic capacity valuation is critical for parcel-locker operations. DBP achieves a higher overall profit than the AOP benchmark, an AOP-inspired heuristic, a myopic optimization benchmark, and several rule-based policies, keeps post-acceptance drops low, and is within 5.2\% of the upper bound. In a practical-scale instance where solving the AOP is infeasible, DBP remains scalable and again achieves the highest profit.

This paper contributes to the literature in five main ways. First, it develops a dynamic admission, placement, and relocation model for parcel-locker systems with stochastic pickups, hard delivery deadlines, size-substitutable capacity, customer preferences, and intra-locker reconfiguration. Second, it introduces a scalable DBP that uses a deterministic fluid relaxation to obtain state-dependent marginal values for locker capacity and pending commitments, and shows that the same relaxation yields an upper bound on the profit of any policy. Third, it develops an ALP-based benchmark for smaller instances, which allows us to compare DBP against a strong approximate dynamic-programming policy, and a scalable heuristic derived from its structure. Fourth, it provides a validated, interpretable machine-learning translation of DBP into if--then rules that can be applied without solving an optimization model. Fifth, it quantifies the value of operational flexibility, including backup-locker placement, intra-locker relocation, and credit for expected future capacity.

The main model assumes that accepted orders become available for locker placement immediately after admission, allowing us to isolate the core locker-capacity management trade-off. Because real systems may involve upstream fulfillment or transportation delays, Appendix~\ref{app:stochastic_lead_time} extends the formulation to stochastic transportation lead times. The remainder of the paper is organized as follows. Section~\ref{sec:lit} reviews related literature. Section~\ref{sec:problem} defines the problem setting. Section~\ref{sec:formulation} presents the MDP formulation. Section~\ref{sec:methodology} develops the deterministic fluid relaxation, DBP, and ALP benchmark. Section~\ref{sec:numerics} presents the numerical experiments. Section~\ref{sec:conclusion} concludes.

\section{Literature Review}
\label{sec:lit}

Last-mile delivery (LMD) remains one of the most costly and environmentally burdensome segments of the logistics network. LMD operations account for an estimated 28\% to 53\% of total delivery costs and contribute substantially to urban congestion and greenhouse gas emissions \citep{moradi2025systematic}. A persistent source of inefficiency is the ``not-at-home'' problem of attended home deliveries. For instance, \citet{allen2018understanding} report that up to 14\% of deliveries in the UK fail on the first attempt, generating substantial additional costs \citep{dumez2021matheurisc}. Logistics service providers (LSPs) have therefore increasingly adopted unattended shared delivery locations (SDLs), particularly automated parcel lockers, which act as consolidation points and can reduce both the number of delivery stops and the distance traveled by courier fleets \citep{deutsch2018parcel}.

The literature on parcel locker systems initially focused primarily on strategic network design and location planning. Early studies draw on classical facility location theory, formulating locker siting decisions as set-covering, $p$-median, and maximal covering location problems to maximize service coverage while controlling infrastructure investment \citep{akdougan2022parcel, sawik2022multi}. To account for the interaction between planner objectives and customer convenience, bilevel programming models have also been proposed, in which the upper-level problem minimizes system-level costs while the lower-level problem represents customer demand allocation, often through minimization of pick-up travel distance \citep{yang2020parcel}. Related studies have introduced multiobjective optimization models to jointly consider coverage, facility overlap, and capacity utilization \citep{che2022multiobjective}.

A parallel stream of work enriches location models with more realistic representations of customer behavior. Because the attractiveness of a locker depends not only on proximity but also on accessibility, convenience, and perceived service quality, several studies embed random utility models into location and allocation decisions. For example, \cite{rodriguez2024optimizing} applied the Threshold Luce Model to estimate the probability of a customer selecting an available locker. Customer-oriented studies further emphasize that adoption depends on usability and convenience, suggesting that operational decisions must remain sensitive to customer preferences \citep{lemke2016usability}. Nevertheless, most strategic models rely on static locker capacities and deterministic or stationary choice probabilities. These assumptions abstract away from the day-to-day variability in available capacity caused by stochastic arrivals and uncertain pickups, which motivates dynamic operational approaches \citep{mancini2022smart, mancini2023locker}.

Another stream of research integrates parcel lockers directly into vehicle routing models. This includes the Vehicle Routing Problem with Delivery Options \citep{zhou2016location, dumez2021matheurisc} and the Vehicle Routing Problem with Private and Shared Delivery Locations \citep{mancini2021vehicle}, in which an LSP determines whether a parcel is delivered to a customer's home or assigned to an SDL. To further shift demand toward shared lockers, recent studies have examined demand steering and incentives. \citet{mancini2021vehicle} consider financial compensation for customers who retrieve parcels from an SDL, and \citet{galiullina2024demand} propose a two-stage stochastic program that models the probability of customer switching in response to incentives. Moving toward real-time decisions, \citet{akkerman2025learning} formulate the dynamic selection and pricing of out-of-home delivery options as an MDP, showing that state-dependent nudging can improve operational profitability.

As the focus shifts to real-time operations, the central challenge becomes dynamic capacity management under uncertainty. Orders arrive stochastically, parcels differ in size, and pickup times determine how long compartments remain occupied, so the value of accepting an order depends on future demand and uncertain compartment release times as well as on current availability. \citet{sethuraman2024amazon} address this challenge through capacity reservation strategies that use historical data and pickup-time forecasts to protect scarce capacity for future orders.

Recent studies have made important progress on sequential order admission and locker allocation. \citet{sailer2026dynamic} define the dynamic parcel locker demand management problem using an infinite-horizon sequential decision framework and combine Value Function Approximation for demand control with Cost Function Approximation for locker allocation. Their model recognizes heterogeneous compartment sizes and permits cascading upgrades, whereby smaller parcels may be assigned to larger compartments. Similarly, \citet{mancini2025dynamic} study Dynamic Stochastic Parcel Locker Assignment with uncertain pickup times. Their framework evaluates daily admission decisions, late-fulfillment penalties, and maximum storage durations, and uses a machine-learning-based classification approach to support real-time stochastic assignment. A consistent insight across these models is that myopic assignments can substantially restrict future capacity flexibility.

Despite these advances, several limitations remain. Operational models that incorporate heterogeneous locker sizes \citep{grabenschweiger2021vehicle, sailer2026dynamic} typically treat a locker assignment as fixed once a parcel has been placed. They therefore do not consider intra-locker relocation decisions that can recover size-specific capacity. This omission is consequential: if a small parcel occupies a large compartment while smaller compartments later become available, the system may reject future large parcels even though a feasible reconfiguration exists. Existing real-time admission frameworks also do not fully integrate admission control, preference-aware locker assignment, hard placement deadlines, and intra-locker reconfiguration in a single dynamic model.

Addressing these gaps, this paper develops a dynamic framework for order admission, locker assignment, deadline management, and intra-locker relocation under stochastic demand and pickup behavior. Our bid-price approach is grounded in the work of \cite{talluri1998analysis}, who establish that deterministic relaxations can generate asymptotically optimal bid prices as network scale grows. The use of state-dependent prices follows \cite{kunnumkal2010computing} and \cite{balseiro2021dynamic}, who show that static deterministic plans fail to capture critical temporal dynamics in large stochastic networks. We complement the policy with an ALP-based approximate dynamic-programming benchmark, whose adjusted coefficients offer diagnostic insight into the structure of effective decisions, and with a cross-validated translation of the policy into if--then rules that use only observable state information.

\section{Problem Definition}
\label{sec:problem}

\subsection{System Overview}

We consider a delivery company that operates a network of automated parcel lockers as part of a last-mile fulfillment system. Customer delivery requests are generated through e-commerce platforms and are assigned to the delivery company for possible fulfillment through the locker network. The company does not control the underlying platform demand process, but it controls whether to accept or reject requests assigned to its locker network and how accepted requests are subsequently managed.

The locker network is represented by a finite set of locations $\mathcal K$. Each locker $k\in\mathcal K$ contains a finite number of compartments of different sizes. The set of compartment sizes is denoted by $\mathcal U$, and $C_{ku}$ denotes the number of compartments of size $u\in\mathcal U$ at locker $k$. Locker capacity is reusable but stochastic in duration: once a parcel is placed in a compartment, the compartment remains unavailable until the customer picks up the parcel or the parcel is removed after its pickup window expires.

Customer requests arrive dynamically over time. Each request is characterized by a service class, a parcel size, and a customer preference profile consisting of a first-choice locker and a backup locker. The set of service classes is denoted by $\mathcal G$, the set of parcel sizes by $\mathcal M$, and the set of possible preference profiles by $\Omega$. For a preference profile $\omega\in\Omega$, let $k^1(\omega)$ denote the customer's first-choice locker and let $k^2(\omega)$ denote the customer's backup locker. A service class $g\in\mathcal G$ determines a placement deadline $\Delta_g$: if a request of class $g$ is accepted, the company must place the parcel in a compatible locker compartment within $\Delta_g$ periods. Accepted requests that have not yet been placed are stored as pending delivery commitments. If a pending order reaches its deadline and cannot be placed, the order is dropped and a penalty is incurred. This permits controlled overbooking while making missed placement commitments costly.

The delivery company controls the final locker assignment subject to the customer's first-choice and backup lockers. Assigning a parcel to the backup locker is feasible but less desirable, and it incurs a backup-placement penalty that depends on the service class and parcel size. This structure captures the priority of satisfying the customer's primary location preference while allowing the use of a backup location when doing so improves capacity utilization or prevents a missed placement commitment.

A placed parcel may also be moved between compatible compartments within the same locker. Such a move does not change the customer-facing locker address; it only changes the internal mapping between the parcel and a physical compartment, and therefore provides a recourse mechanism for recovering size-specific capacity.

The decision problem thus combines three interacting decisions: admission of new requests, assignment of accepted parcels to locker compartments, and intra-locker reconfiguration of already placed parcels. These decisions are coupled through stochastic arrivals and pickups, hard placement deadlines, customer preferences, and the substitutable but size-constrained structure of locker capacity.

\subsection{Size Compatibility and Capacity Substitution}

Parcels and compartments are categorized by ordered size classes, and a parcel can be placed in a compartment of the same size or larger. The compatibility indicator $\chi_{mu}$ equals $1$ if $u\ge m$, so that a parcel of size $m$ fits in a compartment of size $u$, and $0$ otherwise.

Size substitution creates an important tradeoff. Placing a small parcel in a larger compartment may reduce immediate rejection, but it can also consume capacity that may be valuable for future larger parcels. Conversely, reserving larger compartments too conservatively can leave compatible capacity unused. Intra-locker relocation modifies this tradeoff, because an initially oversized placement need not remain fixed until pickup. If smaller compatible capacity becomes available later, the company can downsize the parcel and recover the larger compartment, provided that the value of recovered capacity justifies the handling cost.

Truck routing and vehicle capacity are not modeled. The truck is assumed to visit all lockers during each operating period with sufficient capacity to perform placements, removals, and relocations, which isolates the locker-capacity control problem from vehicle-routing considerations.

\subsection{Timing}

Time is discrete, and each period represents one operating day. Customer requests are generated continuously by the platform during a day and are accumulated into a batch observed by the delivery company at the next decision epoch. The sequence of events within a period is as follows:
\begin{enumerate}[label=(\arabic*), itemsep=1pt, topsep=3pt]
    \item The company observes the current occupancy and pending-order states and the vector of new requests by service class, parcel size, and preference profile.
    \item The company decides how many requests of each type to accept and reject. Accepted requests enter the pending-order state with their corresponding placement deadlines.
    \item At the beginning of the locker visit, parcels whose pickup windows have expired are removed.
    \item Already placed parcels may be relocated between compatible compartments within the same locker.
    \item Pending accepted parcels, including newly accepted requests, may be placed into compatible available compartments at the first-choice locker or, with a penalty, at the backup locker.
    \item Pending parcels that reach their placement deadline and cannot be placed are dropped, incurring a penalty.
    \item Customers pick up placed parcels stochastically during the day.
    \item Parcels that are not picked up age by one period, pending orders move one period closer to their deadlines, and a new batch of requests is accumulated.
\end{enumerate}

\subsection{Costs and Revenues}

The company earns revenue $r_{gm}$ when it accepts a request of service class $g$ and parcel size $m$. Holding cost $\eta_{ku}$ is incurred for each period that a compartment of size $u$ at locker $k$ remains occupied after placement and relocation decisions have been made. Removal cost $\delta_{gm}$ is incurred when an expired unpicked parcel of class $g$ and size $m$ is removed from the locker system.

Relocation cost $\kappa_{kuu'}$ is incurred when a parcel is moved within locker $k$ from a compartment of size $u$ to a compartment of size $u'$. Let $\psi^B_{gm}$ denote the backup-placement penalty incurred when a request of service class $g$ and parcel size $m$ is assigned to the customer's backup locker. No preference penalty is incurred at the first-choice locker, and relocation creates none because the customer-facing location does not change.

If an accepted order of class $g$ and parcel size $m$ cannot be placed by its deadline, the order is dropped and incurs penalty $\zeta_{gm}$. This penalty represents the operational and service-quality cost of accepting a request that the company ultimately fails to place in the locker network. The drop penalty is assumed to be large relative to acceptance revenue, so dropping is permitted but strongly discouraged. The company's objective is to maximize expected discounted profit over an infinite horizon. Profit accounts for admission revenue, holding costs, removal costs, relocation costs, backup-placement penalties, and penalties for accepted orders that miss their placement deadlines. %

\section{Formulation}
\label{sec:formulation}

This section formulates the parcel-locker capacity-control problem as a discounted infinite-horizon Markov decision process. 

\subsection{Notation}

The main sets, parameters, state variables, and decision variables are summarized below.

{\small\setlength{\LTpre}{4pt}\setlength{\LTpost}{6pt}
\begin{longtable}{ll}
\caption{Notation and descriptions.} \label{tab:notation} \\
\toprule
Notation & Description \\
\midrule
\endhead
$\mathcal{K}$ & Set of locker locations, indexed by $k$ \\
$\mathcal{U}$ & Set of compartment sizes, indexed by $u$ \\
$\mathcal{M}$ & Set of parcel sizes, indexed by $m$ \\
$\mathcal{G}$ & Set of service classes, indexed by $g$ \\
$\Omega$ & Set of customer preference profiles, indexed by $\omega$ \\
$k^1(\omega)$ & First-choice locker under preference profile $\omega$ \\
$k^2(\omega)$ & Backup locker under preference profile $\omega$ \\
$\mathcal{A}$ & Set of dwell ages, indexed by $a$ \\
$\mathcal{A}^+$ & Set of active, non-expired dwell ages \\
$\mathcal{T}_g$ & Set of remaining placement times for class $g$, indexed by $\tau$ \\
$C_{ku}$ & Number of compartments of size $u$ at locker $k$ \\
$\chi_{mu}$ & Compatibility indicator for parcel size $m$ and compartment size $u$ \\
$\Delta_g$ & Placement deadline for service class $g$ \\
$B$ & Maximum pickup window after placement \\
$r_{gm}$ & Revenue from accepting a class-$g$, size-$m$ request \\
$\eta_{ku}$ & Holding cost for occupying a compartment of size $u$ at locker $k$ \\
$\delta_{gm}$ & Removal cost for an expired class-$g$, size-$m$ parcel \\
$\kappa_{kuu'}$ & Cost of relocating a parcel within locker $k$ from size $u$ to size $u'$ \\
$\psi^B_{gm}$ & Backup-placement penalty for assigning a class-$g$, size-$m$ request to its backup locker \\
$\zeta_{gm}$ & Penalty for dropping an accepted class-$g$, size-$m$ order \\
$q_{ga}$ & Conditional pickup probability for a class-$g$ parcel at dwell age $a$ \\
$\lambda_{gm}$ & Arrival rate of class-$g$, size-$m$ requests per period, over all preference profiles \\
$p_\omega$ & Probability that a request has preference profile $\omega$ \\
$\gamma$ & Discount factor \\
\bottomrule
\end{longtable}}

The dwell-age set is $\mathcal{A}=\{1,\ldots,B+1\}$, where the active dwell ages are $\mathcal{A}^{+}=\mathcal{A}\setminus\{B+1\}=\{1,\ldots,B\}$. Parcels with ages in $\mathcal{A}^{+}$ remain eligible for customer pickup, whereas parcels reaching age $B+1$ have exhausted the pickup window and are removed at the beginning of the next locker visit. For each service class $g\in\mathcal{G}$, the remaining placement-time set is $\mathcal{T}_g=\{1,\ldots,\Delta_g\}$.

\subsection{State Variables}

At a decision epoch, the system state is
$s=(n,b,\xi)$.
The occupancy variable $n_{kugma}$ denotes the number of parcels in locker $k$, compartment size $u$, service class $g$, parcel size $m$, and dwell age $a$. Since each locker may contain multiple compartments of the same size, $n_{kugma}$ is an aggregate nonnegative integer count. Physical capacity requires
\begin{align}
\sum_{g\in\mathcal G}
\sum_{m\in\mathcal M}
\sum_{a\in\mathcal A}
n_{kugma}
\le C_{ku},
\qquad
\forall k\in\mathcal K,\ u\in\mathcal U.
\label{eq:state_capacity}
\end{align}

Because forced removals occur before relocation and placement, we define the post-removal occupancy. The number of expired parcels removed at the beginning of the decision epoch is $w_{kugm}=n_{kugm,B+1}$, and the post-removal occupancy and free capacity are
\begin{align}
\hat n_{kugma}
&=
\mathbb I\{a\in\mathcal A^+\}\,n_{kugma},
&&
\forall k,u,g,m,a,
\label{eq:post_removal_occupancy}
\\
\hat f_{ku}
&=
C_{ku}
-
\sum_{g\in\mathcal G}
\sum_{m\in\mathcal M}
\sum_{a\in\mathcal A^+}
\hat n_{kugma},
&&
\forall k,u.
\label{eq:post_removal_free_capacity}
\end{align}

The pending-order variable $b_{gm\omega\tau}$ denotes the number of accepted but not-yet-placed orders of service class $g$, parcel size $m$, preference profile $\omega$, and remaining placement time $\tau$. Preference information is retained while an order is pending because the locker assignment has not yet been determined. For each profile $\omega$, the first-choice locker $k^1(\omega)$ and backup locker $k^2(\omega)$ determine the set of feasible customer-facing locker locations for that request.

The arrival vector is
$\xi=\{\xi_{gm\omega}\}_{g,m,\omega},$
where $\xi_{gm\omega}$ is the number of new requests of type $(g,m,\omega)$ observed at the decision epoch.

\subsection{Decision Variables}

At each decision epoch, the company chooses admission, placement, relocation, and drop decisions.
The admission variables are $\alpha_{gm\omega}$ and $\beta_{gm\omega}$, denoting the number of type-$(g,m,\omega)$ arrivals accepted and rejected, respectively.
The placement variable $y_{kugm\omega\tau}$ denotes the number of pending orders of type $(g,m,\omega,\tau)$ placed into compartments of size $u$ at locker $k$.
The relocation variable $z_{kuu'gma}$ denotes the number of active parcels of class $g$, parcel size $m$, and dwell age $a$ moved within locker $k$ from compartment size $u$ to compartment size $u'$. Relocation is only permitted within the same locker.
The drop variable $d_{gm\omega}$ denotes the number of accepted orders of type $(g,m,\omega)$ with one period of remaining placement time that are not placed and are dropped at the deadline.

\subsection{Feasible Action Set}
\label{sec:core_feasibility}

Let $A=(\alpha,\beta,y,z,d)$ denote the action. The feasible action set $\mathcal B(s)$ contains all actions satisfying the following constraints.

First, admission and rejection account for all arrivals:
\begin{align}
\alpha_{gm\omega}+\beta_{gm\omega}
=
\xi_{gm\omega},
\qquad
\forall g,m,\omega, \quad \text{and }\alpha_{gm\omega},\beta_{gm\omega}\in\mathbb Z_+.
\label{eq:admission_balance}
\end{align}

After admission, the pending-order state becomes
\begin{align}
\bar b_{gm\omega\tau}
=
b_{gm\omega\tau}
+
\mathbb I\{\tau=\Delta_g\}\alpha_{gm\omega},
\qquad
\forall g,m,\omega,\tau.
\label{eq:post_admission_pending}
\end{align}

Placement cannot exceed the number of available pending orders:
\begin{align}
\sum_{k\in\mathcal K}
\sum_{u\in\mathcal U}
y_{kugm\omega\tau}
\le
\bar b_{gm\omega\tau},
\qquad
\forall g,m,\omega,\tau.
\label{eq:placement_pending_limit}
\end{align}

Orders with one period of remaining placement time must either be placed or dropped:
\begin{align}
\sum_{k\in\mathcal K}
\sum_{u\in\mathcal U}
y_{kugm\omega 1}
+
d_{gm\omega}
=
\bar b_{gm\omega 1},
\qquad
\forall g,m,\omega.
\label{eq:deadline_or_drop}
\end{align}

Relocation from an origin compartment type cannot exceed post-removal occupancy:
\begin{align}
\sum_{u'\in\mathcal U}
z_{kuu'gma}
\le
\hat n_{kugma},
\qquad
\forall k,u,g,m,\ a\in\mathcal A^+.
\label{eq:relocation_origin_limit}
\end{align}

For each locker and compartment size, destination capacity accounts for placements, relocations into the compartment size, and relocations out of that compartment size:
\begin{align}
\sum_{g,m,\omega,\tau}
y_{kugm\omega\tau}
+
\sum_{u'\in\mathcal U}
\sum_{g,m}
\sum_{a\in\mathcal A^+}
z_{ku'ugma}
\le
\hat f_{ku}
+
\sum_{u'\in\mathcal U}
\sum_{g,m}
\sum_{a\in\mathcal A^+}
z_{kuu'gma},
\qquad
\forall k,u.
\label{eq:capacity_balance}
\end{align}

Finally, only compatible placements at the first-choice or backup locker and compatible relocations to a different size are permitted:
\begin{align}
y_{kugm\omega\tau}&=0
&&
\text{whenever } \chi_{mu}=0 \text{ or } k\notin\{k^1(\omega),k^2(\omega)\},
\label{eq:placement_compatibility}
\\
z_{kuu'gma}&=0
&&
\text{whenever } \chi_{mu'}=0 \text{ or } u'=u,
\label{eq:relocation_compatibility}
\end{align}
where $y_{kugm\omega\tau},\ z_{kuu'gma},\ d_{gm\omega}\in\mathbb Z_+$.

\subsection{Post-Decision State and Transition Dynamics}
\label{subsec:transition_dynamics}

The transition from the current state $s=(n,b,\xi)$ to the next state $s'=(n',b',\xi')$ follows the sequence of events described in Section~\ref{sec:problem}. We first define the deterministic post-decision quantities generated by a feasible action, and then describe the stochastic pickup and arrival transitions.

Relocation changes compartment-size assignments within the same locker but does not change the locker location, service class, parcel size, or dwell age. For active ages $a\in\mathcal A^+$, occupancy after relocation is
\begin{align}
\bar n_{kugma}
=
\hat n_{kugma}
-
\sum_{u'\in\mathcal U}
z_{kuu'gma}
+
\sum_{u'\in\mathcal U}
z_{ku'ugma},
\qquad
\forall k,u,g,m,a.
\label{eq:post_relocation_occupancy}
\end{align}
After placement, newly placed parcels enter dwell age $1$. Placements are aggregated over preference profiles and remaining placement times because preference information is no longer needed once the parcel has been assigned to a first-choice or backup locker:
\begin{align}
\tilde n_{kugma}
=
\bar n_{kugma}
+
\mathbb I\{a=1\}
\sum_{\omega\in\Omega}
\sum_{\tau\in\mathcal T_g}
y_{kugm\omega\tau},
\qquad
\forall k,u,g,m,a\in\mathcal A^+.
\label{eq:post_placement_occupancy}
\end{align}
For the expired age, $\bar n_{kugm,B+1}=\tilde n_{kugm,B+1}=0$.
The post-placement and post-drop pending state is
\begin{align}
\tilde b_{gm\omega\tau}
=
\bar b_{gm\omega\tau}
-
\sum_{k\in\mathcal K}
\sum_{u\in\mathcal U}
y_{kugm\omega\tau}
-
\mathbb I\{\tau=1\}d_{gm\omega},
\qquad
\forall g,m,\omega,\tau.
\label{eq:post_decision_pending}
\end{align}

During the period, customers pick up placed parcels stochastically. Let $v_{kugma}$ denote the number of pickups from category $(k,u,g,m,a)$. For active ages $a\in\mathcal A^+$,
\begin{align}
v_{kugma}
\sim
\text{Binomial}\left(\tilde n_{kugma},q_{ga}\right).
\label{eq:pickup_distribution}
\end{align}
Parcels that are not picked up age by one period, those with active dwell age $B$ become expired, and no placed parcel enters the next state with dwell age $1$:
\begin{align}
n'_{kugma}
=
\tilde n_{kugm,a-1}
-
v_{kugm,a-1},
\quad
a=2,\ldots,B+1,
\qquad
n'_{kugm1}=0,
\qquad
\forall k,u,g,m.
\label{eq:occupancy_aging}
\end{align}
Similarly, pending orders that remain unplaced and are not dropped lose one period of remaining placement time, and none carries over with remaining time $\Delta_g$:
\begin{align}
b'_{gm\omega,\tau-1}
=
\tilde b_{gm\omega\tau},
\quad
\tau=2,\ldots,\Delta_g,
\qquad
b'_{gm\omega\Delta_g}=0,
\qquad
\forall g,m,\omega.
\label{eq:pending_aging}
\end{align}

Finally, the next arrival vector $\xi'$ is drawn from the exogenous arrival distribution. Together, pickup realizations and the next arrival vector define the stochastic information $W'$ and the transition kernel $\mathbb P(s'\mid s,A)$.

\subsection{Reward Function}

The one-period reward equals admission revenue minus holding, removal, relocation, backup-placement, and drop costs:
\begin{align}
r(s,A)
={}&
\sum_{g\in\mathcal G}
\sum_{m\in\mathcal M}
\sum_{\omega\in\Omega}
r_{gm}\alpha_{gm\omega}
-
\sum_{k\in\mathcal K}
\sum_{u\in\mathcal U}
\sum_{g\in\mathcal G}
\sum_{m\in\mathcal M}
\sum_{a\in\mathcal A^+}
\eta_{ku}\tilde n_{kugma}
\nonumber\\
&-
\sum_{k\in\mathcal K}
\sum_{u\in\mathcal U}
\sum_{g\in\mathcal G}
\sum_{m\in\mathcal M}
\delta_{gm}w_{kugm}
-
\sum_{k\in\mathcal K}
\sum_{\substack{u,u'\in\mathcal U\\u'\neq u}}
\sum_{g\in\mathcal G}
\sum_{m\in\mathcal M}
\sum_{a\in\mathcal A^+}
\kappa_{kuu'}z_{kuu'gma}
\nonumber\\
&-
\sum_{u\in\mathcal U}
\sum_{g\in\mathcal G}
\sum_{m\in\mathcal M}
\sum_{\omega\in\Omega}
\sum_{\tau\in\mathcal T_g}
\psi^B_{gm}y_{k^2(\omega)ugm\omega\tau}
-
\sum_{g\in\mathcal G}
\sum_{m\in\mathcal M}
\sum_{\omega\in\Omega}
\zeta_{gm}d_{gm\omega}.
\label{eq:one_period_reward}
\end{align}

The first term is the revenue from accepted requests. The remaining terms are, respectively, the holding cost of planned occupancy, removal cost for expired parcels, relocation cost, backup-placement penalty, and penalty for accepted orders dropped at their placement deadlines.

\subsection{MDP Formulation}

The state space is
\[
\mathcal S
=
\left\{
s=(n,b,\xi):
n \text{ satisfies } \eqref{eq:state_capacity},
\ b\in\mathbb Z_+^{|\mathcal G||\mathcal M||\Omega||\mathcal T|},
\ \xi\in\mathbb Z_+^{|\mathcal G||\mathcal M||\Omega|}
\right\},
\]
where $\mathcal T$ denotes the collection of feasible remaining-time indices across service classes.

For each state $s\in\mathcal S$, the feasible action set $\mathcal B(s)$ is the set of all integer actions
\[
A=(\alpha,\beta,y,z,d)
\]
satisfying the constraints in Section~\ref{sec:core_feasibility}. The company's objective is to choose a nonanticipative policy $\pi\in\Pi$ that maximizes expected discounted profit:
\begin{align}
\max_{\pi\in\Pi}
\mathbb E^\pi
\left[
\sum_{\ell=0}^{\infty}
\gamma^\ell
r(s^\ell,A^\ell)
\right].
\label{eq:mdp_objective}
\end{align}

The optimal value function satisfies the Bellman equation
\begin{align}
V^*(s)
=
\max_{A\in\mathcal B(s)}
\left\{
r(s,A)
+
\gamma
\mathbb E
\left[
V^*(s')
\mid s,A
\right]
\right\},
\qquad
\forall s\in\mathcal S.
\label{eq:bellman_equation}
\end{align}

The next section develops an approximation that exploits the capacity-control interpretation of this problem.

\section{Solution Methodology}
\label{sec:methodology}

The Bellman equation in \eqref{eq:bellman_equation} is intractable for realistically sized locker networks because of the high-dimensional capacity state, stochastic pickups, deadline-constrained commitments, size substitution, customer preferences, and relocation decisions. We therefore develop a scalable dynamic bid-price policy based on a finite-horizon deterministic fluid relaxation. Its dual values provide state-dependent prices for locker capacity and pending commitments, which guide admission, placement, and relocation decisions.
Subsection~\ref{subsec:dbp_post_removal_state} defines the fluid state, Subsection~\ref{subsec:fluid_relaxation} presents the fluid relaxation, and Subsection~\ref{subsec:bid_prices} derives the bid prices. Subsections~\ref{subsec:bid_price_surrogate}--\ref{subsec:core_dbp_rules} present the corresponding decision rules, while Subsection~\ref{subsec:alp_benchmark} describes the ALP/AOP benchmark used for small instances and structural diagnostics.

\subsection{Post-Removal State and Bid-Price Approximation}
\label{subsec:dbp_post_removal_state}

At a decision epoch, the system observes the pre-decision state $s=(n,b,\xi)$, and expired parcels are removed before relocation and placement. The bid-price policy therefore first computes the post-removal occupancy $\hat n$ and free capacity $\hat f$ defined in \eqref{eq:post_removal_occupancy}--\eqref{eq:post_removal_free_capacity}.

Given a feasible action $A\in\mathcal B(s)$, let $(\tilde n,\tilde b)$ denote the post-placement occupancy and pending state defined in \eqref{eq:post_placement_occupancy} and \eqref{eq:post_decision_pending}, and let $\mathcal V(\tilde n,\tilde b)=\mathbb E[V^*(s')\mid\tilde n,\tilde b]$ denote the post-decision value, where the expectation is over customer pickups and the next arrival vector. An optimal action maximizes $r(s,A)+\gamma\mathcal V(\tilde n,\tilde b)$ over $\mathcal B(s)$. Accurately approximating $\mathcal V(\cdot)$ over the full state space is difficult because the shape of the true value function is unknown. Instead, DBP approximates marginal downstream values by solving a deterministic fluid relaxation initialized at the observed post-removal state $(\hat n,b,\xi)$.

\subsection{Deterministic Fluid Relaxation}
\label{subsec:fluid_relaxation}

The deterministic fluid relaxation is solved over a finite lookahead horizon $H$. It replaces stochastic arrivals and pickups by their conditional expectations and relaxes integer decision variables to continuous variables. Its purpose is not to prescribe a complete deterministic plan, but to estimate marginal values of scarce capacity and pending commitments.

Let $\bar n^h_{kugma}$ denote the expected number of parcels in locker $k$, compartment size $u$, service class $g$, parcel size $m$, and dwell age $a$ at lookahead period $h$, and let $\bar b^h_{gm\omega\tau}$ denote the expected number of pending orders of type $(g,m,\omega,\tau)$, for $h=0,\ldots,H$. The first lookahead period uses the observed arrivals, $\bar{\xi}^{0}_{gm\omega}=\xi_{gm\omega}$, whereas subsequent periods use the expected arrivals $\bar{\xi}^{h}_{gm\omega}=\lambda_{gm}p_{\omega}$ for $h=1,\ldots,H-1$. In each period $h=0,\ldots,H-1$, the continuous decisions are $\bar{A}^{h}=(\bar{\alpha}^{h},\bar{\beta}^{h},\bar{y}^{h},\bar{z}^{h},\bar{d}^{h})$, corresponding to admission, rejection, placement, relocation, and dropping. The constraints mirror those of the MDP. Unless stated otherwise, they hold for all indices, all $a\in\mathcal A^+$, and all $h=0,\ldots,H-1$.

The period-$0$ values are fixed to the observed post-removal state, and admission determines the expected pending state:
\begin{align}
\bar n^0_{kugma}
&=
\hat n_{kugma}\ (a\in\mathcal A),
\qquad
\bar b^0_{gm\omega\tau}
=
b_{gm\omega\tau},
\label{eq:fluid_initial_n}
\\
\bar\alpha^h_{gm\omega}
+
\bar\beta^h_{gm\omega}
&=
\bar\xi^h_{gm\omega},
\label{eq:fluid_admission_balance}
\\
\bar b^{h,+}_{gm\omega\tau}
&=
\bar b^h_{gm\omega\tau}
+
\mathbb I\{\tau=\Delta_g\}\bar\alpha^h_{gm\omega}.
\label{eq:fluid_post_admission_pending}
\end{align}
Placement is limited by available pending orders, and due orders must either be placed or dropped:
\begin{align}
\sum_{k\in\mathcal K}
\sum_{u\in\mathcal U}
\bar y^h_{kugm\omega\tau}
&\le
\bar b^{h,+}_{gm\omega\tau},
\label{eq:fluid_placement_pending_limit}
\\
\sum_{k\in\mathcal K}
\sum_{u\in\mathcal U}
\bar y^h_{kugm\omega 1}
+
\bar d^h_{gm\omega}
&=
\bar b^{h,+}_{gm\omega 1}.
\label{eq:fluid_deadline_or_drop}
\end{align}
Relocation cannot exceed expected active occupancy, and the restrictions on placements and relocation destinations in \eqref{eq:placement_compatibility}--\eqref{eq:relocation_compatibility} also apply to $\bar y^h$ and $\bar z^h$:
\begin{align}
\sum_{u'\in\mathcal U}
\bar z^h_{kuu'gma}
&\le
\bar n^h_{kugma}.
\label{eq:fluid_relocation_origin}
\end{align}
Expected occupancy after relocation and placement, and the resulting capacity constraints, are
\begin{align}
\bar n^{h,P}_{kugma}
&=
\bar n^h_{kugma}
-
\sum_{u'\in\mathcal U}
\bar z^h_{kuu'gma}
+
\sum_{u'\in\mathcal U}
\bar z^h_{ku'ugma}
+
\mathbb I\{a=1\}
\sum_{\omega\in\Omega}
\sum_{\tau\in\mathcal T_g}
\bar y^h_{kugm\omega\tau},
\label{eq:fluid_post_placement}
\\
\sum_{g\in\mathcal G}
\sum_{m\in\mathcal M}
\sum_{a\in\mathcal A^+}
\bar n^{h,P}_{kugma}
&\le
C_{ku}.
\label{eq:fluid_capacity_constraint}
\end{align}
Finally, the expected pending state and occupancy evolve according to
\begin{align}
\bar b^{h+1}_{gm\omega,\tau-1}
&=
\bar b^{h,+}_{gm\omega\tau}
-
\sum_{k\in\mathcal K}
\sum_{u\in\mathcal U}
\bar y^h_{kugm\omega\tau},
\quad
\tau=2,\ldots,\Delta_g,
\qquad
\bar b^{h+1}_{gm\omega,\Delta_g}=0,
\label{eq:fluid_pending_transition}
\\
\bar n^{h+1}_{kugma}
&=
(1-q_{g,a-1})\bar n^{h,P}_{kugm,a-1},
\quad
a=2,\ldots,B+1,
\qquad
\bar n^{h+1}_{kugm1}=0.
\label{eq:fluid_occupancy_transition}
\end{align}
Age $B+1$ represents parcels that were not picked up by the end of the active pickup window and become expired.

Let $\bar r^h$ denote the deterministic expected one-period reward in lookahead period $h$:
\begin{align}
\bar r^h
=
&
\sum_{g,m,\omega}
r_{gm}\bar\alpha^h_{gm\omega}
-
\sum_{k,u,g,m}
\sum_{a\in\mathcal A^+}
\eta_{ku}\bar n^{h,P}_{kugma}
-
\sum_{k,u,u',g,m}
\sum_{a\in\mathcal A^+}
\kappa_{kuu'}\bar z^h_{kuu'gma}
\nonumber\\
&
-
\sum_{u,g,m,\omega,\tau}
\psi^B_{gm}
\bar y^h_{k^2(\omega)ugm\omega\tau}
-
\sum_{g,m,\omega}
\zeta_{gm}\bar d^h_{gm\omega}
-
\sum_{k,u,g,m}
\delta_{gm}\bar n^h_{kugm,B+1}.
\label{eq:fluid_reward}
\end{align}

The horizon-$H$ fluid relaxation is
\begin{align}
\max_{\{\bar A^h,\bar n^h,\bar b^h\}_{h=0}^{H-1}}
\quad
&
\sum_{h=0}^{H-1}
\gamma^h \bar r^h
\label{eq:fluid_relaxation_obj}
\\
\text{s.t.}
\quad
&
\eqref{eq:fluid_initial_n}-\eqref{eq:fluid_reward},
\nonumber\\
&
\bar A^h\ge 0,\quad
\bar n^h\ge 0,\quad
\bar b^h\ge 0,
\qquad
h=0,\ldots,H-1,
\nonumber
\end{align}
where $\gamma$ is the lookahead discount factor.

The same relaxation also provides a performance guarantee. For a given $\gamma\in(0,1]$, let $Z_T(\hat n,b)$ denote the optimal value of \eqref{eq:fluid_relaxation_obj}, that is, the maximum of $\sum_{h=0}^{T-1}\gamma^h\bar r^h$, when $H=T$ and expected arrivals $\mathbb E[\xi_{gm\omega}]$ are used in every period, including $h=0$.

\begin{proposition}
\label{prop:fluid_bound}
For any policy $\pi\in\Pi$, horizon $T$, and the same discount factor $\gamma$, the expected discounted profit earned by $\pi$ over $T$ periods from post-removal state $(\hat n,b)$ is at most $Z_T(\hat n,b)$.
\end{proposition}

\begin{proof}

    Fix $\pi$ and set each fluid variable equal to the expected value of the corresponding state or action under $\pi$. The constraints of the MDP hold on every sample path and are linear, so they also hold in expectation. Arrivals do not depend on the policy and have mean $\mathbb E[\xi_{gm\omega}]$. Given the post-placement occupancy, the pickups in \eqref{eq:pickup_distribution} have conditional mean $q_{ga}\tilde n_{kugma}$, so expected occupancy satisfies \eqref{eq:fluid_occupancy_transition}. The expected values are therefore feasible for the relaxation. Because the one-period reward is linear, their objective value equals the expected discounted profit of $\pi$, which cannot exceed the optimal value $Z_T(\hat n,b)$.

\end{proof}

The bound holds for the optimal policy, which cannot be computed at this scale, and therefore limits the profit that any policy, including DBP, leaves unrealized. Section~\ref{subsec:optimality_gap} reports the resulting gaps.

\subsection{Capacity and Pending-Commitment Bid Prices}
\label{subsec:bid_prices}

The dual information from the fluid relaxation is used to approximate marginal downstream values. Let $\pi^h_{ku}$ denote the nonnegative marginal value of increasing the capacity $C_{ku}$ by one unit in the capacity constraint \eqref{eq:fluid_capacity_constraint} at lookahead period $h$. We refer to $\pi^h_{ku}$ as the capacity bid price. Larger values of $\pi^h_{ku}$ indicate that compartments of size $u$ at locker $k$ are more valuable or more scarce.

Similarly, DBP assigns a pending-commitment value
$\varphi_{gm\omega\tau}$ to each pending order type $(g,m,\omega,\tau)$.
For non-due orders with $\tau\ge 2$, this value is obtained from the
dual variable of the first-period fluid pending-transition constraint
\eqref{eq:fluid_pending_transition}. This dual measures the marginal
value, under the fluid relaxation, of carrying one additional pending
commitment of type $(g,m,\omega,\tau)$ into the next remaining-time state.
For due orders with $\tau=1$, we set $\varphi_{gm\omega 1}=\zeta_{gm}$, reflecting the immediate drop penalty avoided by resolving a due commitment.

In the implementation, we use the first-period values, $\pi_{ku}\equiv \pi^0_{ku}$ and $\varphi_{gm\omega\tau}\equiv \varphi^0_{gm\omega\tau}$, and recompute them at each decision epoch, so that they reflect the current occupancy, pending-order mix, and observed arrivals.

\subsection{Bid-Price Surrogate and Marginal Rules}
\label{subsec:bid_price_surrogate}

The bid prices can be interpreted through a one-period bid-price surrogate. For a feasible action $A\in\mathcal B(s)$, let $\Delta N_{ku}(A)$ denote the net increase in occupied capacity of compartment size $u$ at locker $k$ after relocation and placement, relative to the post-removal state. Let $\tilde b_{gm\omega\tau}(A)$ denote the post-decision pending state induced by action $A$. The surrogate objective is
\begin{align}
r(s,A)
-
\sum_{k\in\mathcal K}
\sum_{u\in\mathcal U}
\pi_{ku}\Delta N_{ku}(A)
+
\sum_{g,m,\omega,\tau}
\varphi_{gm\omega\tau}
\left(
b_{gm\omega\tau}
-
\tilde b_{gm\omega\tau}(A)
\right).
\label{eq:bid_price_action_problem}
\end{align}
The first term is the expected immediate reward. The second term charges the action for consuming scarce locker capacity. The third term credits the action for reducing pending commitments, with larger credit for more urgent or more valuable commitments.

Rather than solving the surrogate action problem exactly at every decision epoch, DBP exploits its marginal decomposition, which yields interpretable scores for admission, placement, and relocation that are applied sequentially. This decomposition is central to scalability: the computationally intensive step is the continuous fluid relaxation, while the integer decisions are produced by tractable rules.

\subsection{Core DBP Admission, Relocation, and Placement Rules}
\label{subsec:core_dbp_rules}

For a new request of type $(g,m,\omega)$, accepting the request generates immediate revenue $r_{gm}$ but also creates a pending placement commitment with deadline $\Delta_g$. The request can ultimately be served by the customer's first-choice locker $k^1(\omega)$ or backup locker $k^2(\omega)$, using any compatible compartment size $u\ge m$. DBP estimates the opportunity cost of accepting this request as the least costly feasible first-choice or backup assignment option, adjusted for backup-placement penalty and the value of the new pending commitment:
\begin{align}
\Gamma_{gm\omega}
=
\min_{\substack{k\in\{k^1(\omega),k^2(\omega)\},\ u\in\mathcal U:\\ u\ge m}}
\left\{
\pi_{ku}
+
\mathbb I\{k=k^2(\omega)\}\psi^B_{gm}
\right\}
+
\varphi_{gm\omega,\Delta_g}.
\label{eq:admission_opportunity_cost}
\end{align}
The first term inside the minimization is the state-dependent opportunity cost of using capacity $(k,u)$, and the second term is the backup-placement penalty incurred only when the backup locker is used. The final term reflects the downstream value associated with creating a new pending commitment with $\Delta_g$ periods remaining. Note that while the fluid relaxation prices immediate placement via $\pi_{ku}$ and pending carryover via $\varphi_{gm\omega,\Delta_g}$ as alternative fulfillment paths, deterministic linear programming relaxations replace stochastic arrivals and capacity releases with their expectations and therefore yield optimistic upper-bound approximations in network capacity-control problems with overbooking penalties \citep{kunnumkal2012randomized}. Accordingly, Equation \eqref{eq:admission_opportunity_cost} conservatively combines the minimum immediate capacity-plus-preference cost with the pending-commitment shadow cost $\varphi_{gm\omega,\Delta_g}$ to buffer admission decisions against pickup and arrival variability and to curb costly deadline drops.

The resulting admission surplus is
\begin{align}
S^\alpha_{gm\omega}
=
r_{gm}
-
\Gamma_{gm\omega}.
\label{eq:admission_surplus}
\end{align}

The core DBP admission rule processes arrival types in decreasing order of $S^\alpha_{gm\omega}$ and accepts economically attractive requests, i.e., requests satisfying
\begin{align}
S^\alpha_{gm\omega}\ge 0.
\label{eq:bid_price_admission_rule}
\end{align}

Relocation is used to rebalance size-specific capacity within a locker. Consider a parcel of class $g$, size $m$, and dwell age $a$ currently occupying compartment size $u$ at locker $k$. Moving this parcel to compartment size $u'$ is feasible only if $u'\ne u$ and $u'\ge m$. Under the bid-price approximation, the local surplus from this relocation is
\begin{align}
S^z_{kuu'gma}
=
\pi_{ku}
-
\pi_{ku'}
+
\eta_{ku}
-
\eta_{ku'}
-
\kappa_{kuu'}.
\label{eq:relocation_surplus}
\end{align}
DBP considers feasible relocation moves and performs positive-surplus relocations in decreasing order of $S^z_{kuu'gma}$, subject to origin occupancy and destination capacity. This rule captures the main operational role of relocation: moving smaller parcels out of oversized compartments when doing so frees capacity that is more valuable for future demand. In the numerical implementation, proactive relocation is restricted to downsizing moves, $u'<u$, to avoid unnecessary handling and to protect flexible larger compartments. Upward placement remains allowed when the bid-price placement rule identifies it as the least costly feasible assignment, but proactive upward relocation of already placed parcels is suppressed.

For a pending order $(g,m,\omega,\tau)$, assigning the parcel to locker $k$ and compartment size $u$ incurs the bid-price placement cost
\begin{align}
C^y_{kugm\omega\tau}
=
\mathbb I\{k=k^2(\omega)\}\psi^B_{gm}
+
\eta_{ku}
+
\pi_{ku}
-
\varphi_{gm\omega\tau},
\qquad
u\ge m,\quad
k\in\{k^1(\omega),k^2(\omega)\}.
\label{eq:placement_bid_price_cost}
\end{align}
The cost includes the backup-placement penalty when the backup locker is used, holding cost, and opportunity cost of consuming capacity. The final term, $-\varphi_{gm\omega\tau}$, gives credit for resolving a pending commitment, with greater credit for commitments that are more urgent or more valuable to resolve.

\begin{figure}[h]
\centering
\includegraphics[width=0.92\textwidth]{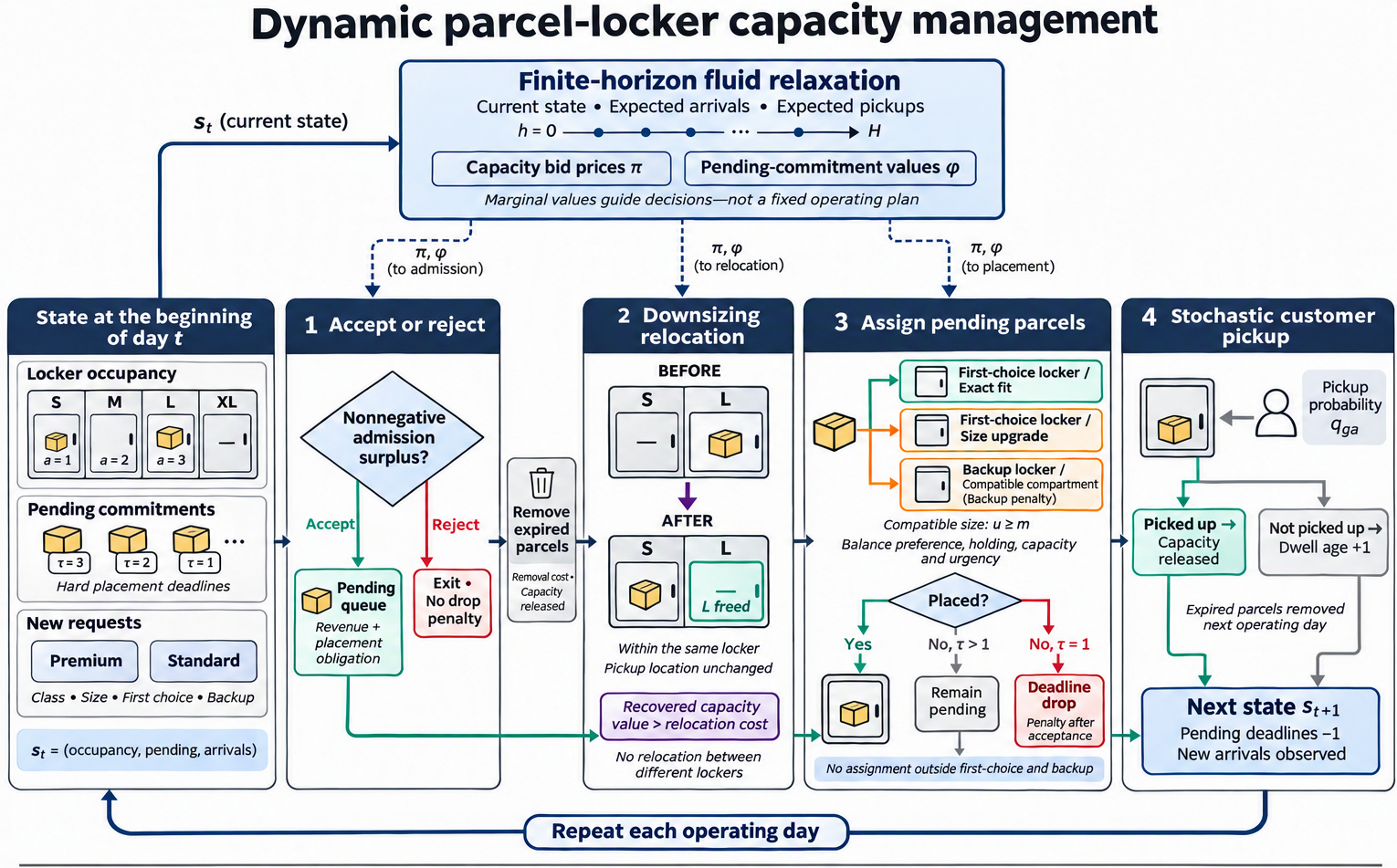}
\caption{Decision making diagram using DBP policy during daily operational cycle of the parcel-locker network.}
\label{fig:DBP_daily_operational_cycle}
\end{figure}

Pending orders are processed in increasing remaining placement time $\tau$, with ties broken by decreasing parcel size and service priority. Given current free capacity $F_{ku}$ after removals and proactive relocation, DBP chooses
\begin{align}
(k^*,u^*)
\in
\argmin_{\substack{k\in\{k^1(\omega),k^2(\omega)\},\ u\in\mathcal U:\\ u\ge m,\ F_{ku}>0}}
C^y_{kugm\omega\tau}.
\label{eq:bid_price_placement_rule}
\end{align}
This rule allows controlled size substitution and backup-locker use. A smaller parcel may be placed in a larger compartment, but only when the larger compartment has sufficiently low opportunity cost relative to the alternatives. Similarly, the backup locker may be used when first-choice placement is unavailable or sufficiently costly relative to the backup option. Figure~\ref{fig:DBP_daily_operational_cycle} summarizes the daily operations and how the DBP makes the decisions.

\subsection{ALP Benchmark and Adjusted-Coefficient Diagnostics}
\label{subsec:alp_benchmark}

We also compute an approximate dynamic-programming benchmark for small instances. It provides a stronger comparison policy than purely myopic or rule-based heuristics, and it offers diagnostic information about the marginal incentives embedded in the dynamic program.

For an infinite-horizon discounted MDP, the Bellman inequalities admit the exact value-function linear programming formulation
\begin{align}
\min_V \quad
&
\sum_{s\in\mathcal S}\mu(s)V(s)
\label{eq:exact_value_lp_obj}
\\
\text{s.t.}\quad
&
V(s)
\ge
r(s,A)
+
\gamma
\mathbb E[V(s')\mid s,A],
\qquad
\forall s\in\mathcal S,\ A\in\mathcal B(s),
\label{eq:exact_value_lp_constraints}
\end{align}
where $\mu(s)>0$ is a state-relevance distribution. Solving
\eqref{eq:exact_value_lp_obj}--\eqref{eq:exact_value_lp_constraints}
exactly is intractable because both the state space and the feasible action set are large. We therefore approximate the value function using an affine architecture,
\begin{align}
\widehat V(s;\theta)
=
\theta_0
+
\sum_{k,u,g,m}
\sum_{a\in\mathcal A}
\theta^n_{kugma}n_{kugma}
+
\sum_{g,m,\omega,\tau}
\theta^b_{gm\omega\tau}b_{gm\omega\tau}.
\label{eq:affine_value_function_compact}
\end{align}
The coefficient $\theta^n_{kugma}$ represents the marginal continuation value of one additional parcel occupying a compartment of size $u$ at locker $k$, for service class $g$, parcel size $m$, and dwell age $a$. Similarly, $\theta^b_{gm\omega\tau}$ represents the marginal continuation value of one additional accepted but unplaced order of type $(g,m,\omega)$ with $\tau$ periods remaining before its placement deadline.

Substituting \eqref{eq:affine_value_function_compact} into the exact value-function LP yields the approximate linear program
\begin{align}
\min_\theta \quad
&
\sum_{s\in\mathcal S}\mu(s)\theta^\top\phi(s)
\label{eq:alp_obj_compact}
\\
\text{s.t.}\quad
&
\theta^\top\phi(s)
\ge
r(s,A)
+
\gamma
\mathbb E[\theta^\top\phi(s')\mid s,A],
\qquad
\forall s\in\mathcal S,\ A\in\mathcal B(s).
\label{eq:alp_constraints_compact}
\end{align}

The ALP is solved by a primal cutting-plane procedure. Let $\mathcal C^r$ denote the set of Bellman inequalities included in the restricted master problem at iteration $r$. Early restricted master problems may be unbounded because the initial cuts may not sufficiently constrain all coefficients. We therefore solve the regularized problem
\begin{align}
\min_\theta
\left\{
\sum_{s\in\mathcal S}\mu(s)\theta^\top\phi(s)
+
\nu\|\theta\|_2^2
\right\}
\quad\text{s.t.}\quad
\theta^\top\phi(s)
-
\gamma
\mathbb E[\theta^\top\phi(s')\mid s,A]
\ge
r(s,A),
\quad
(s,A)\in\mathcal C^r,
\label{eq:regularized_alp_compact}
\end{align}
where the small penalty $\nu>0$ prevents unboundedness and anchors coefficients of state components that are not yet represented by the current cuts. The pricing problem then searches for the most violated Bellman inequality:
\begin{align}
\max_{s\in\mathcal S,\,A\in\mathcal B(s)}
\left\{
r(s,A)
+
\gamma
\mathbb E[\theta^{r\top}\phi(s')\mid s,A]
-
\theta^{r\top}\phi(s)
\right\}.
\label{eq:alp_pricing_compact}
\end{align}
If the maximum violation exceeds a tolerance $\epsilon>0$, the corresponding state-action pair is added to $\mathcal C^r$; otherwise, the algorithm terminates. Every $100$ iterations, we set $\nu=0$ and check whether the unregularized master problem is bounded. If it is, the regularization term is removed permanently; otherwise, the algorithm continues with it until the next checkpoint.

The greedy policy induced by the ALP, referred to as the approximate optimal policy (AOP), selects
\begin{align}
A^\theta(s)
\in
\argmax_{A\in\mathcal B(s)}
\left\{
r(s,A)
+
\gamma
\mathbb E[\widehat V(s';\theta)\mid s,A]
\right\}.
\label{eq:aop_policy_compact}
\end{align}
For large instances, solving \eqref{eq:aop_policy_compact} repeatedly is computationally expensive. We therefore use AOP as a small-instance benchmark and as a source of structural diagnostics.

Because the reward function and transition equations are linear in the action variables, the AOP objective can be written as a mixed-integer action problem with adjusted marginal coefficients. For accepting a request of type $(g,m,\omega)$, placing a pending order $(g,m,\omega,\tau)$ in locker $k$ and compartment size $u$, and relocating an active parcel within locker $k$ from size $u$ to size $u'$, these coefficients are
\begin{align}
\tilde c^\alpha_{gm\omega}
&=
r_{gm}
+
\gamma
\mathbb I\{\Delta_g\ge 2\}
\theta^b_{gm\omega,\Delta_g-1},
\label{eq:alpha_adj_compact}
\\
\tilde c^{y}_{kugm\omega\tau}
&=
-\eta_{ku}
-
\mathbb I\{k=k^2(\omega)\}\psi^B_{gm}
+
\gamma(1-q_{g1})\theta^n_{kugm,2}
-
\gamma
\mathbb I\{\tau\ge 2\}
\theta^b_{gm\omega,\tau-1},
\label{eq:y_adj_reduced_compact}
\\
\tilde c^z_{kuu'gma}
&=
-\kappa_{kuu'}
+
\eta_{ku}
-
\eta_{ku'}
+
\gamma(1-q_{ga})
\left(
\theta^n_{ku'gm,a+1}
-
\theta^n_{kugm,a+1}
\right),
\quad a\in\mathcal A^+.
\label{eq:z_adj_compact}
\end{align}
The admission coefficient combines immediate revenue with the continuation value of the order if it remains pending. The placement coefficient accounts for the holding cost, the backup-placement penalty, the expected continuation value of the placed parcel if it is not picked up during the day, and the pending-order continuation value that is given up when a non-due order is resolved. The relocation coefficient combines the immediate relocation cost, the change in holding cost, and the difference in continuation value between the two compartment sizes. Dropping a due order has coefficient $-\zeta_{gm}$ and no continuation-value effect, and rejection has a coefficient of zero. Equivalently, the drop variables can be eliminated using \eqref{eq:deadline_or_drop}, in which case placing a due order receives an additional avoided-drop contribution $+\zeta_{gm}$.

These coefficients should be interpreted as local marginal incentives. Positive coefficients indicate actions that are attractive before accounting for feasibility interactions, whereas negative coefficients indicate actions that are unattractive unless required by constraints or enabled by interactions with other decisions. The final AOP action is still determined by the full mixed-integer action problem.

\section{Numerical Experiments}
\label{sec:numerics}

This section evaluates DBP against the ALP-induced AOP benchmark, the AOP-inspired heuristic, a myopic optimization benchmark, and several rule-based policies. We first study a small base instance in which AOP is computationally feasible, and then evaluate scalable policies in a practical-size instance. The policies are compared using the performance metrics summarized in Subsection~\ref{subsec:numerical_metrics}.

\subsection{Small Base Instance}
\label{subsec:larger_base_instance}

We first evaluate the policies on a controlled small base instance that preserves the main operational features of the model while remaining computationally tractable for the ALP/AOP benchmark. The instance has two locker locations, two compartment sizes, two parcel sizes, and two service classes. Compartment and parcel sizes are ordered as small and large, and compatibility follows the nested rule $\chi_{mu}=1$ if and only if $u\ge m$. The two service classes represent premium and standard requests. Premium requests have a shorter placement deadline, higher revenue, and faster pickup probabilities. Customer preferences are represented by the two strict rankings of the two lockers. Table~\ref{tab:larger_base_instance_parameters} summarizes the instance parameters.

\begin{table}[htbp]
\centering
\scriptsize
\setlength{\tabcolsep}{1.6pt}
\caption{Small base instance parameters}
\label{tab:larger_base_instance_parameters}
\begin{tabular}{ll|ll}
\toprule
\textbf{Parameter} & \textbf{Value} & \textbf{Parameter} & \textbf{Value} \\
\midrule
Lockers $\mathcal K$ & $\{0,1\}$ & Drop penalty $\zeta_{gm}$ & $140\%$ of $r_{gm}$ \\
Compartment sizes $\mathcal U$ & $0=$ small, $1=$ large & Backup-placement penalty $\psi^B_{gm}$ & $10\%$ of $r_{gm}$ \\
Parcel sizes $\mathcal M$ & $0=$ small, $1=$ large & Preference profiles $\Omega$ & All rankings of $\mathcal K$; $|\Omega|=2$ \\
Service classes $\mathcal G$ & premium $0$, standard $1$ & Discount factor $\gamma$; lookahead $H$ & $0.99$; $5$ periods \\
Capacities $(C_{00},C_{01})$ & $(4,3)$ & Arrival rates $\lambda_{gm}$; $p_\omega$ & $\lambda_{g0}=3,\ \lambda_{g1}=2.5$; $0.5$ \\
Capacities $(C_{10},C_{11})$ & $(4,4)$ & Arrival truncation $\bar\xi_{gm}$ & $6$ per $(g,m)$ pair per period \\
Pickup window $B$ & $3$ active periods & Premium pickup $(q_{01},q_{02},q_{03})$ & $(0.70,0.80,0.90)$ \\
Deadlines $(\Delta_0,\Delta_1)$ & $(3,5)$ & Standard pickup $(q_{11},q_{12},q_{13})$ & $(0.60,0.75,0.85)$ \\
Revenues $(r_{00},r_{01},r_{10},r_{11})$ & $(15,20,10,13)$ & ALP regularization $\nu$; tolerance $\epsilon$ & $0.01$; $10^{-2}$ \\
Holding costs $(\eta_{k0},\eta_{k1})$ & $(1,1.5)$ for each $k$ & Maximum cutting-plane iterations & $100{,}000$ \\
Removal cost $\delta_{gm}$ & $20\%$ of $r_{gm}$ & Warm-up; evaluation horizon & $500$; $1000$ periods per run \\
Relocation cost $\kappa_{kuu'}$ & $1$ for each move, $u'\ne u$ & Replications & $30$ runs \\
\bottomrule
\end{tabular}
\end{table}

Arrivals for each service-class--parcel-size pair are generated from a truncated Poisson distribution with the rates reported in Table~\ref{tab:larger_base_instance_parameters}. Each rate $\lambda_{gm}$ is the total over preference profiles, so approximately 11 requests arrive per day. Conditional on the number of arrivals of a given $(g,m)$ type, each request is assigned to one of the two preference profiles with equal probability. The DBP lookahead equals the longest placement deadline, $H=\max_g\Delta_g=5$, so that it covers the full placement window of every request. Appendix~\ref{app:lookahead} reports the profit and computational time for other values of $H$ and the effect of the drop penalty. The total physical capacity is $15$ compartments, and this value is used as the componentwise upper bound on the pending-order state in the bounded ALP pricing problem. Drop penalties are set substantially above the corresponding revenues, so dropping is feasible but strongly discouraged.

\subsection{Performance Metrics}
\label{subsec:numerical_metrics}

Policies are evaluated by simulation after a warm-up period that generates a representative initial occupancy and pending-order state. Within each replication, all policies are evaluated using common random numbers: the same initial state, arrival sequence, and pickup random numbers are used for every policy. This design reduces simulation noise and supports direct policy comparisons. The discounted formulation is used to derive the policies. Because the discount factor is close to one and performance is measured after a warm-up period, we compare policies by their undiscounted total profit over the evaluation horizon, which reflects long-run operating performance.
We report the overall acceptance rate, first-choice placement, overall profit and its components, occupancy, relocation events per placed parcel, and reliability measured by drop cost and the drop rate after acceptance. Formal definitions are provided in Appendix~\ref{app:performance_metrics}.

\subsection{Benchmark Policies}
\label{subsec:benchmark_policies}

\subsubsection{Myopic Policy}
\label{MYO_pol}

The \textit{myopic policy (MYO)} solves the one-period mixed-integer action problem using only immediate revenue and operating costs, without any downstream value approximation. MYO accepts every request because it ignores future capacity and the possibility of dropping. For the same reason, it postpones each placement until the deadline, since placing a parcel earlier adds holding cost and brings no immediate benefit.

\subsubsection{Rule-Based Heuristics}
\label{rule_based}

The remaining benchmarks are deterministic rule-based policies that differ in how they use size compatibility, customer preferences, and relocation. The \textit{first-compatible policy (FC)} is the most conservative benchmark: it admits and places orders only when exact-size capacity is available and performs no relocation. The \textit{capacity-first best-fit policy (CFBF)} uses compatible rather than exact-size capacity, prioritizes larger parcels in admission, and places each parcel in the smallest compatible available compartment; when placement fails, it may use reactive downsizing relocation to free compatible capacity. The \textit{preference-first policy (PF)} gives priority to customer-location preferences, selecting placements primarily by preference penalty and using downsizing relocation after placement when beneficial. The \textit{proactive relocation best-fit policy (PRBF)} performs proactive downsizing before admission and then applies a capacity-first best-fit placement rule. Detailed pseudocode for all benchmark policies is provided in Appendix~\ref{app:heuristic_pseudocode}.

\subsubsection{AOP-Inspired Heuristic Policy}
\label{H_AOP}

The AOP-inspired heuristic, denoted by H-AOP, converts structural patterns in the adjusted AOP placement and relocation coefficients and in the simulated AOP decisions into scalable decision rules. The coefficients are given in
\eqref{eq:y_adj_reduced_compact} and \eqref{eq:z_adj_compact}. The corresponding coefficient plots and their interpretation are provided in Appendix~\ref{app:haop_coefficients}.

H-AOP prioritizes urgent and larger pending parcels, accounts for first-choice and backup-locker penalties, and permits controlled upward placement when exact-size capacity is unavailable or a larger compartment at the preferred locker avoids a backup penalty. It also uses proactive downsizing relocation to recover scarce larger compartments. Upward relocation is limited to at most one recently placed parcel per day, and is used only when exact-size capacity is tight and a larger compartment is in surplus.

For admission, existing commitments first reserve compatible capacity. H-AOP then admits new requests according to its priority rules and applies a same-day top-up when rejected requests can still be placed immediately. Finally, the future-release top-up in Subsection~\ref{subsubsubsec:future_release_topup} may accept additional requests supported by risk-adjusted expected capacity releases before their deadlines. Detailed pseudocode is provided in Appendix~\ref{H_AOP_alg}.

\subsubsection{Future-Release Admission Top-Up}
\label{subsubsubsec:future_release_topup}

The admission rules of H-AOP and the rule-based policies may be conservative because they do not fully credit capacity likely to be released through customer pickups before an order's deadline. For these policies, we therefore add a future-release top-up that reconsiders initially rejected arrivals without changing the underlying placement and relocation rules.

For a class-$g$ parcel at dwell age $a$, the probability of release within the next $h$ periods is
\begin{align}
p^{\mathrm{rel}}_{ga}(h)
=
\begin{cases}
1-\displaystyle\prod_{r=0}^{h-1}
\left(1-q_{g,a+r}\right), & a+h\leq B,\\[6pt]
1, & a+h>B.
\end{cases}
\label{eq:future_release_probability}
\end{align}
The corresponding risk-adjusted release budget for locker $k$, compartment size $u$, and horizon $h$ is
\begin{align}
B^{\mathrm{rel}}_{kuh}
=
\rho
\sum_{g\in\mathcal G}
\sum_{m\in\mathcal M}
\sum_{a\in\mathcal A^+}
\tilde n_{kugma}
p^{\mathrm{rel}}_{ga}(h),
\label{eq:future_release_budget}
\end{align}
where the release credit $\rho\in[0,1]$ is the fraction of expected releases that the policy is willing to count on. With $\rho=0$, the budget is zero and the top-up is disabled; with $\rho=1$, all expected releases are credited. The credit only affects admission: it determines how many rejected requests are reconsidered and accepted as pending orders.

Existing pending commitments reserve this budget before rejected arrivals are reconsidered. A rejected request $(g,m,\omega)$ may then be accepted if its deadline satisfies the minimum top-up horizon and a compatible feasible pair satisfies
\begin{align}
k\in\{k^1(\omega),k^2(\omega)\},
\qquad
u\geq m,
\qquad
B^{\mathrm{rel}}_{ku,\Delta_g}\geq 1.
\label{eq:future_release_acceptance}
\end{align}
An accepted request is added to the pending state, and one unit of the corresponding cumulative budget is reserved, as detailed in Appendix~\ref{app:release_topup}. The top-up is not part of DBP, AOP, or MYO. DBP and AOP value future capacity through the fluid relaxation and the approximate value function, respectively, and MYO accepts every request. The results of these three policies therefore do not depend on $\rho$.

\subsection{Computational Results -- Small Base Instance}
\label{subsec:small_base_results}

\begin{figure}[H]
    \centering

    \begin{subfigure}[t]{0.49\textwidth}
        \centering
        \includegraphics[
            width=\linewidth
        ]{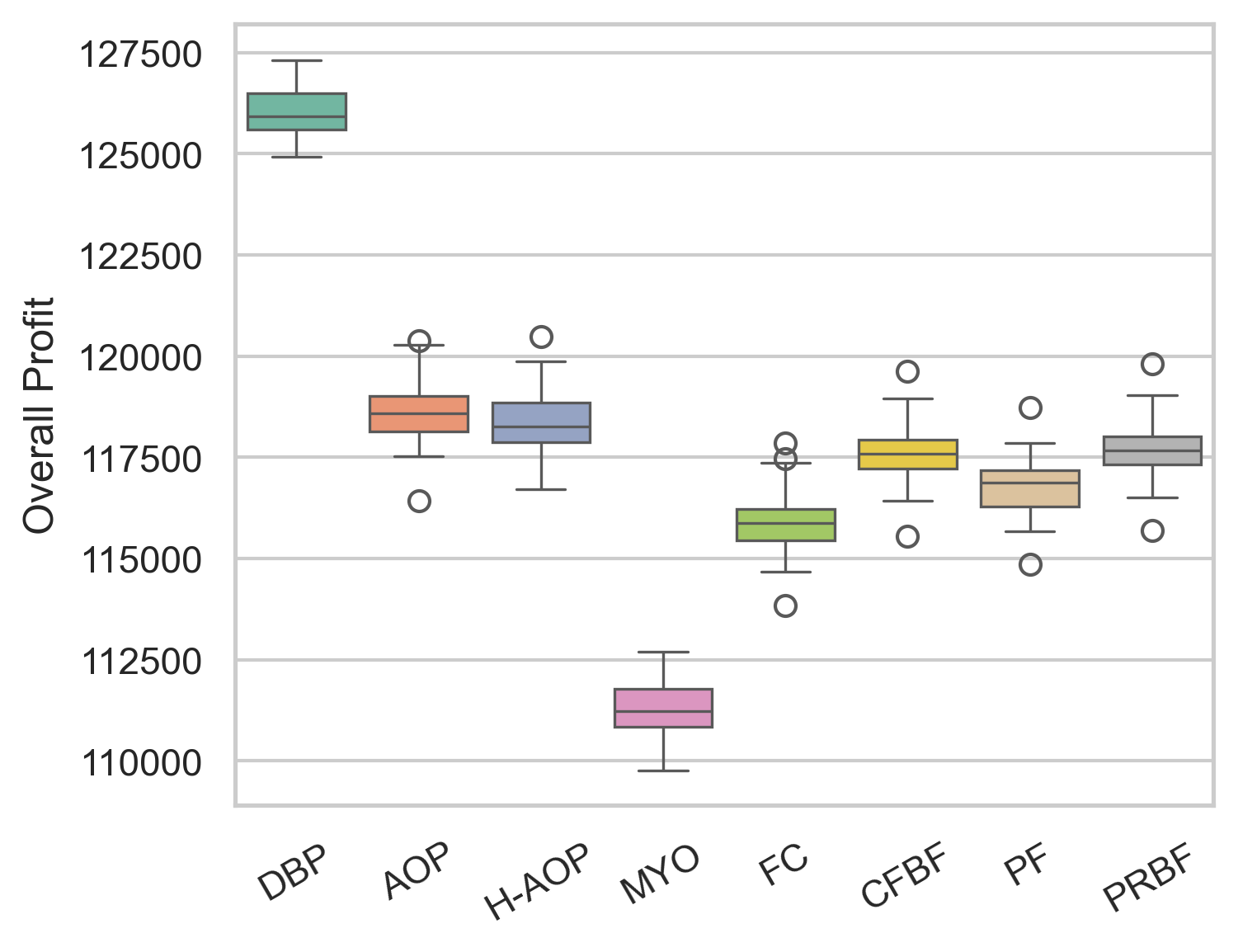}
        \caption{No future-release credit, $\rho=0$.}
        \label{fig:small_base_profit_no_risk}
    \end{subfigure}
    \hfill
    \begin{subfigure}[t]{0.49\textwidth}
        \centering
        \includegraphics[
            width=\linewidth
        ]{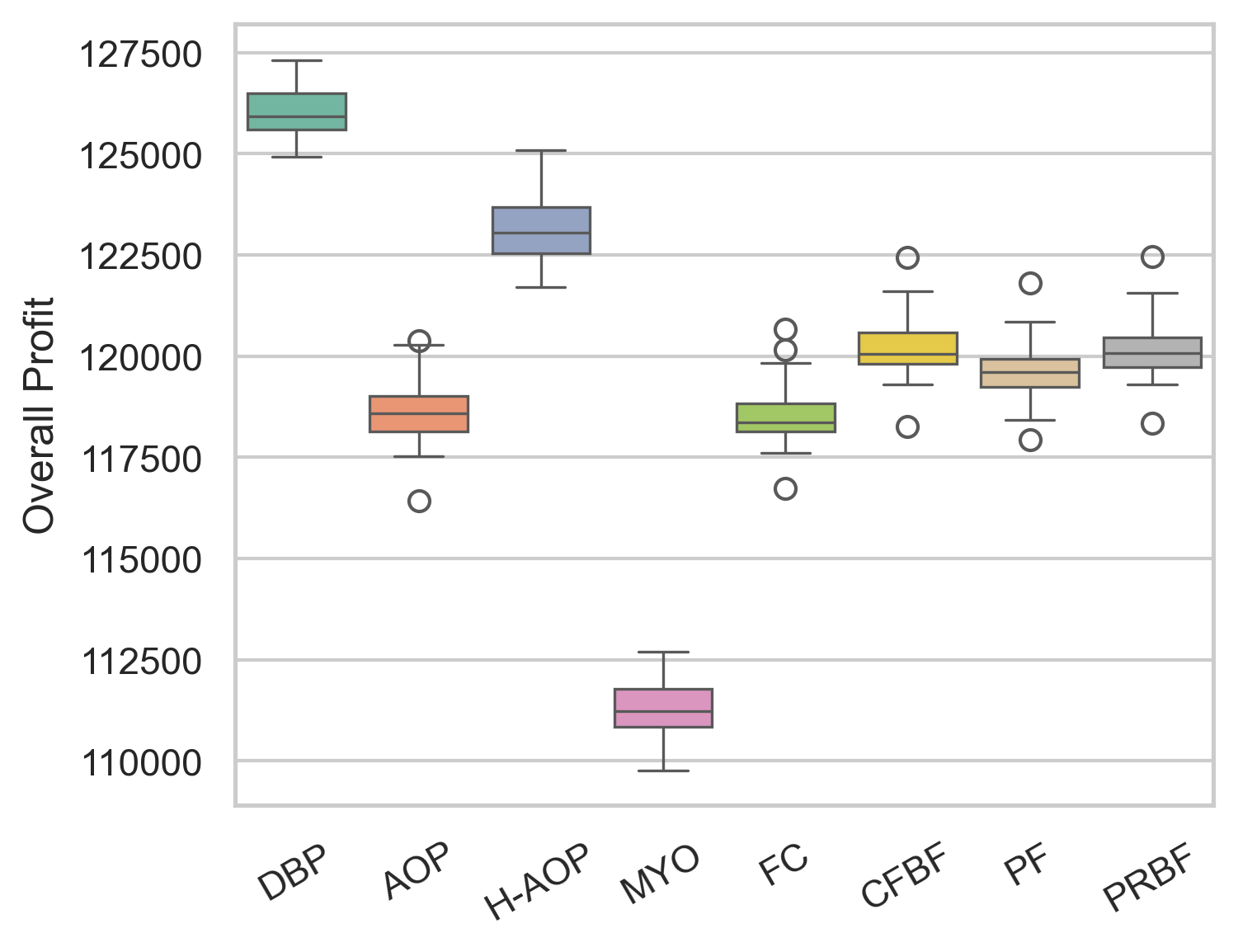}
        \caption{Full expected-release credit, $\rho=1$.}
        \label{fig:small_base_profit_full_risk}
    \end{subfigure}

    \caption{Overall profit distributions in the small base instance without
    and with full expected-release credit.}
    \label{fig:small_base_profit_risk_comparison}
\end{figure}

We evaluate the policies under no future-release credit ($\rho=0$) and full expected-release credit ($\rho=1$), using 30 independent replications per scenario. Table~\ref{tab:policy_performance_comparison_large} reports the average profit, acceptance, post-acceptance drop, and relocation rates, while Figure~\ref{fig:small_base_profit_risk_comparison} shows the corresponding profit distributions. 

DBP achieves the highest profit in both scenarios, with an average profit of $126{,}026.91$ and an acceptance rate of $95.03\%$. DBP, AOP, and MYO do not use the top-up, so their results are the same in both scenarios. MYO accepts all arrivals and postpones placements, and its $14.58\%$ post-acceptance drop rate reduces its profit to $111{,}261.50$.

Future-release credit primarily benefits H-AOP and the rule-based policies. H-AOP shows the largest improvement: profit increases by $4{,}698.98$ ($3.97\%$), and acceptance rises by $3.61$ percentage points. Under $\rho=1$, H-AOP becomes the strongest non-DBP policy, although DBP retains a profit advantage of $2{,}852.76$ ($2.32\%$). FC, CFBF, PF, and PRBF gain between $2.08\%$ and $2.44\%$ in profit, with acceptance increasing by approximately $2.25$--$2.41$ percentage points.

The additional admissions create negligible post-acceptance dropping for H-AOP and the rule-based policies. Relocation also remains limited, except for AOP and H-AOP, which relocate approximately $3$--$4\%$ of placed parcels, and the moderate increase observed for CFBF. Overall, the results show that future-release credit corrects part of the conservatism of simpler admission rules, while DBP, which prices future capacity directly, retains the highest profit without it.

The experiments were conducted on a 2025 Mac Studio with an M4 Max processor and 36 GB of unified memory. The cutting-plane algorithm generated 12,892 cuts and converged in approximately 55 minutes, while the 30-replication simulation required approximately 1 minute.

\begin{table}[h]
\centering
\caption{Policy performance in the small base instance with and without future-release credit}
\label{tab:policy_performance_comparison_large}

\renewcommand{\arraystretch}{1.18}
\setlength{\tabcolsep}{4.2pt}

\resizebox{\textwidth}{!}{%
\begin{tabular}{llrrrrrrrr}
\toprule
\textbf{Metric}
&
\makecell{\textbf{Future-release}\\\textbf{credit}}
&
\textbf{DBP}
&
\textbf{AOP}
&
\textbf{H-AOP}
&
\textbf{MYO}
&
\textbf{FC}
&
\textbf{CFBF}
&
\textbf{PF}
&
\textbf{PRBF}
\\
\midrule

\multirow{3}{*}{%
    \makecell[l]{Average\\overall profit}%
}
& $\rho=0$
& $126{,}026.91$
& $118{,}620.39$
& $118{,}475.17$
& $111{,}261.50$
& $115{,}914.69$
& $117{,}635.73$
& $116{,}811.10$
& $117{,}731.00$
\\

& $\rho=1$
& $126{,}026.91$
& $118{,}620.39$
& $123{,}174.15$
& $111{,}261.50$
& $118{,}550.44$
& $120{,}231.83$
& $119{,}659.84$
& $120{,}182.14$
\\

& Difference
& $0.00$
& $0.00$
& $\mathbf{+4{,}698.98}$
& $0.00$
& $+2{,}635.75$
& $+2{,}596.10$
& $+2{,}848.74$
& $+2{,}451.14$
\\
\midrule

\multirow{3}{*}{%
    \makecell[l]{Acceptance\\rate (\%)}%
}
& $\rho=0$
& $95.03$
& $86.16$
& $87.43$
& $100.00$
& $82.71$
& $85.04$
& $84.96$
& $85.06$
\\

& $\rho=1$
& $95.03$
& $86.16$
& $91.03$
& $100.00$
& $85.01$
& $87.40$
& $87.37$
& $87.31$
\\

& \makecell[l]{Difference\\(p.p.)}
& $0.00$
& $0.00$
& $\mathbf{+3.61}$
& $0.00$
& $+2.31$
& $+2.36$
& $+2.41$
& $+2.25$
\\
\midrule

\multirow{2}{*}{%
    \makecell[l]{Drop rate after\\ acceptance (\%)}%
}
& $\rho=0$
& $0.1573$
& $0.0129$
& $0.0019$
& $14.5768$
& $0.0016$
& $0.0008$
& $0.0035$
& $0.0008$
\\

& $\rho=1$
& $0.1573$
& $0.0129$
& $0.0061$
& $14.5768$
& $0.0015$
& $0.0008$
& $0.0045$
& $0.0008$
\\
\midrule

\multirow{2}{*}{%
    \makecell[l]{Relocation\\rate (\%)}%
}
& $\rho=0$
& $0.1375$
& $3.5268$
& $3.5497$
& $0.8301$
& $0.0000$
& $0.0015$
& $0.0000$
& $0.0000$
\\

& $\rho=1$
& $0.1375$
& $3.5268$
& $3.2330$
& $0.8301$
& $0.0000$
& $0.4447$
& $0.0000$
& $0.0000$
\\
\bottomrule
\end{tabular}%
}

\begin{minipage}{0.98\textwidth}
\vspace{1.5mm}
\footnotesize
\textit{Notes:}
Results are based on 30 independent replications.
The no-risk scenario sets $\rho=0$, whereas the full-credit scenario
sets $\rho=1$.
``Difference (p.p.)'' reports percentage-point changes.
H-AOP denotes the scalable AOP-inspired heuristic used in the
implementation.
\end{minipage}
\end{table}

The ALP becomes computationally prohibitive as the state and action spaces grow. For an instance with three lockers and three parcel and compartment sizes, the cutting-plane algorithm did not converge within 48 hours. The larger-scale experiments therefore exclude AOP and focus on DBP, H-AOP, and the rule-based policies. DBP retains its original formulation, while H-AOP and the rule-based policies use the future-release top-up.

Appendix~\ref{app:sensitivity_analysis} examines the value of backup-locker flexibility and intra-locker relocation across the four configurations $P_0R_0$, $P_0R_1$, $P_1R_0$, and $P_1R_1$. Table~\ref{tab:small-s2-configs-costs} and Figure~\ref{fig:sens_P_and_R_figure1} show that backup flexibility produces the largest profit gains across all policies by expanding feasible placement options and reducing deadline drops. Relocation provides a further gain for every policy that actively relocates parcels (DBP, H-AOP, and CFBF), both with and without backup lockers. Although smaller, this gain requires no additional capacity and leaves the customer's pickup location unchanged.

\subsection{Optimality Gap}
\label{subsec:optimality_gap}

We use Proposition~\ref{prop:fluid_bound} to assess how much profit remains beyond the policies tested. For each of the 30 replications, we solve the relaxation with $T=1000$ and $\gamma=1$ from the same initial state as the simulation, which matches the undiscounted profit reported in Table~\ref{tab:policy_performance_comparison_large}. The average upper bound is $132{,}874$. Panel A of Table~\ref{tab:optimality_gap} shows that DBP is within $5.15\%$ of this bound, compared with $7.30\%$ for H-AOP and at least $9.51\%$ for the other policies.

These values overstate the true optimality gaps, because the bound ignores the randomness of arrivals and pickups and allows fractional decisions, which no implementable policy can exploit. To examine this effect, Panel B multiplies all capacities and arrival rates by a common factor, which reduces the relative variability of the system. The DBP gap falls from $5.15\%$ to $2.31\%$ when the system is eight times larger. This pattern suggests that a substantial part of the gap at the base scale is due to randomness rather than to the decisions of DBP.

\begin{table}[htbp]
\centering
\scriptsize
\setlength{\tabcolsep}{5pt}
\begin{threeparttable}
\caption{Gap to the fluid upper bound in the small base instance (30 replications)}
\label{tab:optimality_gap}
\begin{tabular}{l cccccccc}
\toprule
\multicolumn{9}{l}{\textbf{Panel A. All policies at the base scale} (upper bound: 132{,}874)} \\
\midrule
Policy & DBP & H-AOP & CFBF & PRBF & PF & AOP & FC & MYO \\
Gap (\%) & 5.15 & 7.30 & 9.51 & 9.55 & 9.95 & 10.73 & 10.78 & 16.27 \\
\midrule
\multicolumn{9}{l}{\textbf{Panel B. DBP as capacities and arrival rates grow}} \\
\midrule
Scale factor & \multicolumn{2}{c}{1} & \multicolumn{2}{c}{2} & \multicolumn{2}{c}{4} & \multicolumn{2}{c}{8} \\
DBP profit & \multicolumn{2}{c}{126,027} & \multicolumn{2}{c}{257,401} & \multicolumn{2}{c}{518,086} & \multicolumn{2}{c}{1,041,583} \\
Upper bound & \multicolumn{2}{c}{132,874} & \multicolumn{2}{c}{266,514} & \multicolumn{2}{c}{533,143} & \multicolumn{2}{c}{1,066,164} \\
Gap (\%) & \multicolumn{2}{c}{5.15} & \multicolumn{2}{c}{3.42} & \multicolumn{2}{c}{2.82} & \multicolumn{2}{c}{2.31} \\
\bottomrule
\end{tabular}
\begin{tablenotes}
\footnotesize
\item \textit{Notes:} The gap is $100(1-\text{average profit}/\text{average bound})$. H-AOP and the rule-based policies use $\rho=1$. In Panel B, the arrival truncation is scaled by the same factor.
\end{tablenotes}
\end{threeparttable}
\end{table}

\subsection{Translating DBP into If--Then Operating Rules}
\label{subsec:dbp_rules}

DBP decisions follow from the surpluses in \eqref{eq:admission_surplus} and \eqref{eq:relocation_surplus} and the placement cost in \eqref{eq:placement_bid_price_cost}, whose inputs are dual prices that an operator does not observe. To show when these surpluses lead to acceptance, relocation, or a particular placement, we translate DBP into rules using classification trees \citep{breiman1984classification} that rely only on observable state information. We simulate DBP alone on the small base instance for 200 independent replications of 5,000 days, each after a 500-day warm-up. The resulting dataset contains one million operating days and 10.3 million placements, and its random seeds differ from those used in the policy comparison.

We fit one tree per decision. The admission tree predicts whether an arriving request type is accepted. The relocation tree considers locker-days on which a small parcel occupies a large compartment while a small compartment is free. The placement tree considers parcels with at least two feasible compartment options. Candidate predictors describe the request and the numbers of free compartments, new requests, pending orders, and due orders; no bid price is included. Two predictors summarize congestion after expired parcels are removed: the large backlog $L_t$, defined as large parcels on hand minus free large compartments, and the total backlog $T_t$, defined as all parcels on hand minus all free compartments. Parcels on hand are pending orders plus the current day's requests, and both quantities are totals over all lockers.

We use 160 replications for five-fold cross-validation and fitting, and hold out the other 40. Folds are formed by replication, so days from the same sample path never appear in both training and validation data. To keep the rules readable, we allow at most four leaves and select the smallest tree whose cross-validated accuracy is within 0.5 percentage points of the best such tree. On the same folds and predictors, we also evaluate a majority-class baseline, logistic regression, a random forest, and gradient boosting. These models indicate how much accuracy is given up in exchange for interpretability.

\begin{figure}[t]
    \centering
    \includegraphics[width=\textwidth]{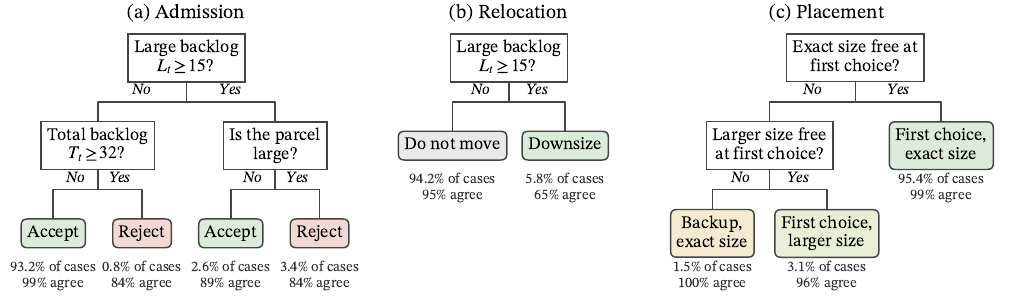}
    \caption{If--then approximation of DBP in the small base instance. ``Agree'' is the share of training cases in a leaf for which DBP makes the same decision. Placement percentages refer to parcels with at least two feasible options.}
    \label{fig:dbp_rule_trees}
\end{figure}

Figure~\ref{fig:dbp_rule_trees} gives the following operating rules:
\begin{enumerate}[label=(\roman*), itemsep=1pt, topsep=3pt]
    \item \textit{Admission.} If the large backlog $L_t$ is at least 15, reject new large requests and accept small ones. Otherwise, accept all requests unless the total backlog $T_t$ is at least 32, in which case reject all new requests.
    \item \textit{Relocation.} If $L_t$ is at least 15, move small parcels out of large compartments into free small compartments in the same locker. Otherwise, do not relocate.
    \item \textit{Placement.} Place parcels as soon as a compatible compartment is free, in this order: exact size at the first-choice locker, larger size at the first-choice locker, and then the backup locker.
\end{enumerate}
Both thresholds are slightly more than twice the corresponding installed capacity (7 large compartments and 15 in total). Thus, DBP accepts orders well beyond the space currently free because it anticipates pickups before the placement deadlines, and it becomes selective only when the backlog exceeds roughly two full turns of the network. The same large-backlog signal triggers both the protection of large compartments at admission and their recovery through relocation.

Table~\ref{tab:dbp_rules_fidelity} compares the models. Gradient boosting is the most accurate model for all three decisions, but the selected trees are within 0.50 percentage points of it for admission and 0.04 points for placement, and they outperform logistic regression on both. We therefore retain the trees: they give up little accuracy and, unlike the ensembles, can be read and applied directly as operating rules. Because DBP accepts most requests, overall accuracy should be read together with the rejection results: on the hold-out data, the admission tree identifies 74.4\% of DBP's rejections, and 83.6\% of the rejections it recommends match DBP. Relocation is harder to summarize, and the tree is 2.2 points below gradient boosting and 1.1 points below logistic regression. The single-threshold rule identifies 42.6\% of the locker-days on which DBP relocates, with a precision of 66.1\%, so it should be viewed as a guideline rather than a substitute for the relocation surplus.

\begin{table}[H]
\centering
\scriptsize
\setlength{\tabcolsep}{4pt}
\begin{threeparttable}
\caption{Agreement between the if--then rules and DBP decisions, compared with alternative models (\%)}
\label{tab:dbp_rules_fidelity}
\begin{tabular}{l r c c c c c c c}
\toprule
& & \multicolumn{3}{c}{\textbf{Selected tree}} & \multicolumn{4}{c}{\textbf{Alternative models (cross-validation)}} \\
\cmidrule(lr){3-5}\cmidrule(lr){6-9}
\textbf{Decision} & \textbf{Cases} & \textbf{Leaves} & \textbf{Cross-validation} & \textbf{Hold-out} & \textbf{Majority} & \textbf{Logistic} & \textbf{Random forest} & \textbf{Boosting} \\
\midrule
Admission  & 5,959,597 & 4 & $98.03 \pm 0.07$ & 98.10 & 95.22 & 96.78 & 98.38 & 98.53 \\
Relocation &   139,519 & 2 & $93.27 \pm 0.14$ & 93.36 & 91.53 & 94.36 & 94.98 & 95.43 \\
Placement  & 6,774,229 & 3 & $98.99 \pm 0.01$ & 98.99 & 94.49 & 98.64 & 99.02 & 99.03 \\
\bottomrule
\end{tabular}
\begin{tablenotes}
\footnotesize
\item \textit{Notes:} Cross-validation entries are means over five folds, with the standard deviation shown for the selected tree. An admission case is a request type with at least one arrival on a given day, weighted by its number of requests. Each of the 100 trees in the random forest is grown on a bootstrap sample of at most 300,000 cases.
\end{tablenotes}
\end{threeparttable}
\end{table}

Agreement on individual decisions does not guarantee good performance, because small differences can accumulate. We therefore run the rules as a stand-alone policy, without solving any optimization model, on the same 30 replications used in Table~\ref{tab:policy_performance_comparison_large}. We also vary all arrival rates by $\pm20\%$ while keeping the rules fixed; DBP uses the new rates.

\begin{table}[H]
\centering
\scriptsize
\setlength{\tabcolsep}{4.5pt}
\begin{threeparttable}
\caption{Simulated performance of the if--then rules relative to DBP (30 replications)}
\label{tab:dbp_rules_closed_loop}
\begin{tabular}{l l r r r r}
\toprule
\textbf{Arrival rates} & \textbf{Policy} & \textbf{Profit (\$)} & \textbf{Difference from DBP (\$)} & \textbf{Acc. (\%)} & \textbf{Drop (\%)} \\
\midrule
\multirow{2}{*}{Base $-20\%$} & DBP & 107,861.82 & -- & 99.95 & 0.00 \\
 & If--then rules & 107,841.96 & $-19.9 \pm 22.5$ & 99.93 & 0.01 \\
\midrule
\multirow{2}{*}{Base} & DBP & 126,026.91 & -- & 95.03 & 0.16 \\
 & If--then rules & 125,945.63 & $-81.3 \pm 131.7$ & 95.13 & 0.28 \\
\midrule
\multirow{2}{*}{Base $+20\%$} & DBP & 127,920.32 & -- & 81.66 & 0.22 \\
 & If--then rules & 126,328.31 & $-1{,}592.0 \pm 253.3$ & 82.01 & 0.71 \\
\bottomrule
\end{tabular}
\begin{tablenotes}
\footnotesize
\item \textit{Notes:} Differences are paired by replication and shown with 95\% confidence half-widths. ``Drop (\%)'' is the percentage of accepted orders subsequently dropped.
\end{tablenotes}
\end{threeparttable}
\end{table}

Table~\ref{tab:dbp_rules_closed_loop} shows that the rules earn 0.02\% less than DBP when demand is 20\% lower and 0.06\% less at the base arrival rates. Neither difference is statistically significant, and the drop rate remains below 0.3\%. When demand is 20\% higher, the fixed rules remain within 1.24\% of DBP, but this gap is statistically significant, which shows the value of prices that adapt to demand. The thresholds are specific to this instance and should be re-estimated when capacity, demand, or pickup behavior changes; the same simulation and fitting procedure can be reused for this purpose.

\subsection{Computational Results -- Realistic GoLocker-Inspired Instance}
\label{subsec:golocker_practical_results}

To evaluate policy performance and scalability at a realistic urban-network scale, we construct a 50-locker instance inspired by public operational data from New York City's LockerNYC program (operated by GoLocker) available on the NYC Open Data platform through November, 2026 \citep{nycdot_lockernyc_2026, nycdot_lockernyc_reservations_2026}. The public release consists of two linked datasets: a \textit{Reservations} log containing 43,297 parcel-event records across 111 lockers and a \textit{Locations} inventory containing 4,393 individual compartments across 115 lockers in Brooklyn, Queens, and Manhattan.

\subsubsection{Empirical Motivation and Instance Calibration}

\begin{figure}[h] \centering \begin{subfigure}[t]{0.54\textwidth} \centering \includegraphics[ width=\linewidth ]{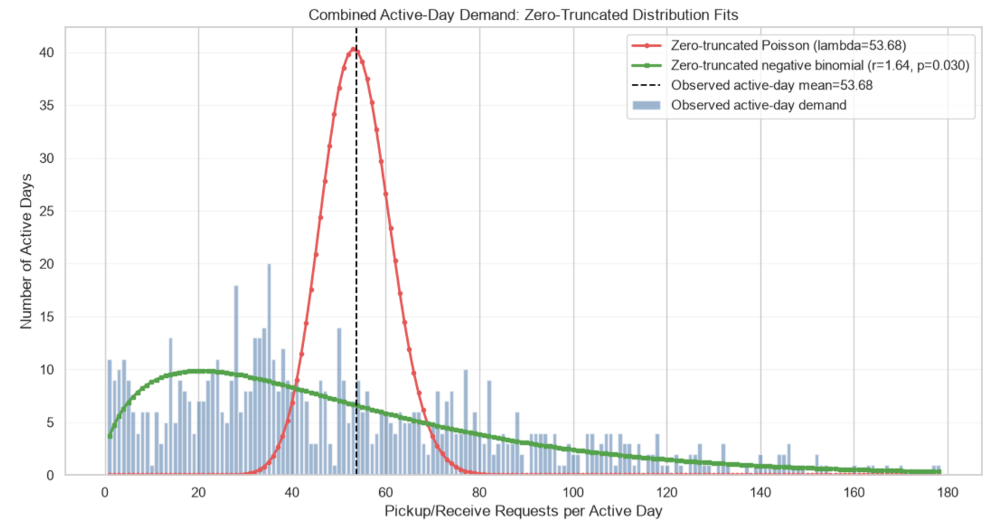} \caption{Empirical active-day inbound demand distribution in the LockerNYC dataset compared with zero-truncated Poisson and zero-truncated negative binomial fits.} \label{fig:golocker_demand_fit} \end{subfigure} \hfill \begin{subfigure}[t]{0.42\textwidth} \centering \includegraphics[ width=\linewidth ]{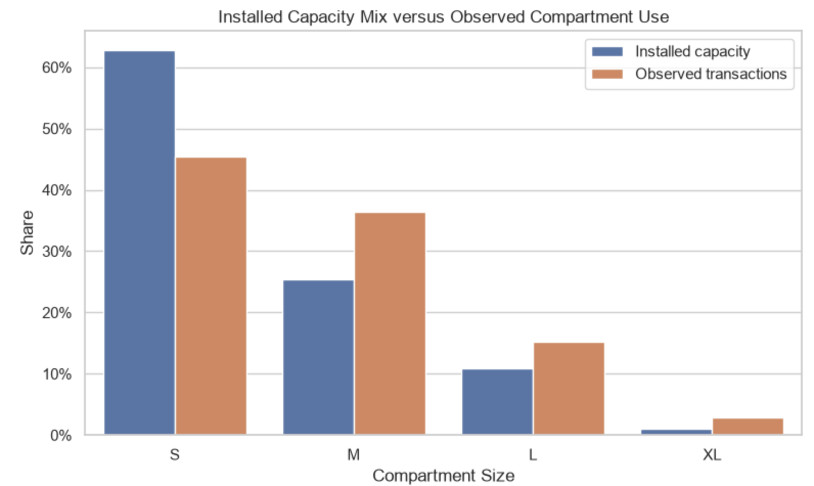} \caption{Installed compartment capacity mix versus observed compartment usage by size in the LockerNYC dataset.} \label{fig:golocker_capacity_vs_use} \end{subfigure} \caption{Empirical demand characteristics and compartment-capacity utilization in the LockerNYC dataset.} \label{fig:golocker_demand_capacity} \end{figure}

Analysis of the LockerNYC data reveals three structural features that directly inform our large-scale testbed. First, locker hardware is standardized around a small set of modular configurations spanning four compartment sizes: Small (S), Medium (M), Large (L), and Extra-Large (XL). Table~\ref{tab:golocker_modules} compares the empirical shares of the six dominant locker modules against the 50-locker network constructed for our experiments, which totals 2,014 compartments (1,258 S, 516 M, 216 L, and 24 XL; 11 lockers are XL-capable). Second, Figure~\ref{fig:golocker_capacity_vs_use} compares the installed compartment-size mix against observed compartment usage across inbound customer-pickup requests (consolidating the \textit{Pickup} and \textit{Receive} transaction labels). Installed capacity is heavily concentrated in Small doors ($62.46\%$), whereas observed transactions place a larger share in Medium ($36.40\%$), Large ($15.20\%$), and XL ($2.90\%$) compartments. Third, daily network arrivals on active days are strongly overdispersed. As shown in Figure~\ref{fig:golocker_demand_fit}, a zero-truncated Poisson distribution fails to capture the empirical spread (mean $53.68$ requests per active day), whereas a zero-truncated negative binomial (ZTNB) distribution ($r = 1.64$, $p = 0.030$) provides a close fit across the entire support.

\begin{table}[h]
\centering
\scriptsize
\setlength{\tabcolsep}{8pt}
\begin{threeparttable}
\caption{Dominant empirical locker modules and their representation in the 50-locker instance}
\label{tab:golocker_modules}
\begin{tabular}{l rr}
\toprule
\textbf{Configuration (S/M/L/XL)} & \textbf{Observed share (\%)} & \textbf{50-locker share (\%)} \\
\midrule
23 / 8 / 4 / 0   & 73.8 & 74.0 \\
37 / 20 / 6 / 2  & 11.2 & 12.0 \\
23 / 16 / 4 / 2  &  5.6 &  6.0 \\
22 / 9 / 4 / 0   &  4.7 &  4.0 \\
35 / 22 / 6 / 2  &  0.9 &  2.0 \\
37 / 12 / 6 / 4  &  0.9 &  2.0 \\
\bottomrule
\end{tabular}
\begin{tablenotes}
\footnotesize
\item \textit{Notes:} Module counts in the 50-locker network are 37, 6, 3, 2, 1, and 1, respectively, yielding 2,014 total compartments.
\end{tablenotes}
\end{threeparttable}
\end{table}

Because the LockerNYC pilot was sized for future demand growth and currently operates at low utilization, we scale the ZTNB arrival mean upward while keeping the shape parameter $r$ fixed to create a balanced, mature-demand regime in which admission, placement, and relocation decisions are operationally consequential. Table~\ref{tab:golocker_demand_capacity} summarizes the resulting expected daily demand by customer class and parcel size alongside the installed compartment capacity. We assume that $20\%$ of arriving customers belong to the premium class ($g=0$) and $80\%$ to the standard class ($g=1$). The parcel-size distribution matches the observed compartment-use shares ($45.50\%$ S, $36.40\%$ M, $15.20\%$ L, $2.90\%$ XL).

\begin{table}[H]
\centering
\scriptsize
\setlength{\tabcolsep}{3pt}
\begin{threeparttable}
\caption{Expected daily demand by customer class and parcel size versus installed compartment capacity}
\label{tab:golocker_demand_capacity}
\begin{tabular}{l rrrrr}
\toprule
\textbf{Customer class / measure} & \textbf{Small} & \textbf{Medium} & \textbf{Large} & \textbf{XL} & \textbf{Total} \\
\midrule
Premium demand  & 31.68 (9.10\%)   & 25.34 (7.28\%)   & 10.58 (3.04\%)  & 2.02 (0.58\%) & 69.62 (20\%) \\
Standard demand & 126.71 (36.40\%) & 101.37 (29.12\%) & 42.33 (12.16\%) & 8.08 (2.32\%) & 278.48 (80\%) \\
\midrule
\textbf{Expected daily demand} & \textbf{158.39 (45.50\%)} & \textbf{126.71 (36.40\%)} & \textbf{52.91 (15.20\%)} & \textbf{10.09 (2.90\%)} & \textbf{348.10 (100\%)} \\
\textbf{Installed capacity} & \textbf{1,258 (62.46\%)} & \textbf{516 (25.62\%)} & \textbf{216 (10.72\%)} & \textbf{24 (1.19\%)} & \textbf{2,014 (100\%)} \\
\bottomrule
\end{tabular}
\begin{tablenotes}
\footnotesize
\item \textit{Notes:} Expected daily demand reflects the zero-truncated negative binomial arrival model scaled by a factor of $6.5$ ($r = 1.639$, scaled $p = 0.00469$, ZTNB mean $348.10$ arrivals/day). Row and column totals are computed from unrounded values.
\end{tablenotes}
\end{threeparttable}
\end{table}

Each locker serves as the first-choice location for one preference profile $\omega$, paired with a nearby backup locker; XL requests are restricted to profiles whose first-choice and backup lockers both contain XL capacity. Spatial demand across lockers follows heterogeneous rank weights to reflect uneven neighborhood demand. We set the maximum active dwell horizon to $B = 3$ days and the maximum placement deadlines to $\Delta_0 = 2$ days for premium customers and $\Delta_1 = 3$ days for standard customers. Conditional daily pickup probabilities are set to $(q_{0,1}, q_{0,2}, q_{0,3}) = (0.82, 0.45, 0.50)$ for premium customers and $(q_{1,1}, q_{1,2}, q_{1,3}) = (0.73, 0.26, 0.40)$ for standard customers. Unit revenues are $\$12.50, \$16.50, \$21.50,$ and $\$27.50$ for standard S, M, L, and XL parcels, with a $20\%$ premium for class $g=0$ ($\$15.00$, $\$20.00$, $\$26.00$, $\$33.00$). Daily holding costs are $\$0.50, \$0.75, \$1.00,$ and $\$1.50$ by compartment size; removal, backup-preference, and drop penalties are set to $20\%$, $25\%$, and $150\%$ of parcel revenue, respectively; intra-locker relocation costs are $\$0.75 + \$0.25|u - u'|$; and the discount factor is $\gamma = 0.99$.

Because the full state space of the 50-locker, 4-size network renders approximate linear programming (AOP) computationally intractable, we evaluate the seven scalable policies---DBP, H-AOP, MYO, FC, CFBF, PF, and PRBF---over 42 independent replications, each consisting of a 500-day warm-up period followed by a 1,000-day evaluation horizon. 

\subsubsection{Policy Performance and Operational Insights}

Table~\ref{tab:golocker_results} reports average overall profit, acceptance rate, post-acceptance drop rate, relocation rate, and all cost components across the 42 replications.

\begin{table}[H]
\centering
\footnotesize
\setlength{\tabcolsep}{3.2pt}
\resizebox{\textwidth}{!}{%
\begin{threeparttable}
\caption{Policy performance and cost breakdown on the 50-locker GoLocker-inspired instance (42 replications)}
\label{tab:golocker_results}
\begin{tabular}{l rrrrrrrrr}
\toprule
\textbf{Policy} & \textbf{Profit (\$)} & \textbf{Acc. (\%)} & \textbf{Drop (\%)} & \textbf{Reloc. (\%)} & \textbf{Hold. (\$)} & \textbf{Remov. (\$)} & \textbf{Pref. (\$)} & \textbf{Reloc. (\$)} & \textbf{Drop Cost (\$)} \\
\midrule
DBP    & \textbf{4,758,519.78} & 92.71 & 0.01 & 0.11 & 318,909.14 & 108,476.64 & 54,041.36 &   373.99 &   1,148.50 \\
H-AOP  & 4,730,110.81          & 93.73 & 0.13 & 0.69 & 383,316.04 & 108,915.63 & 70,957.04 & 2,268.53 &  13,635.64 \\
PRBF   & 4,636,749.19          & 89.73 & 0.00 & 0.00 & 306,173.14 & 103,791.91 & 54,989.11 &     0.00 &       0.00 \\
CFBF   & 4,636,660.78          & 89.73 & 0.00 & 0.00 & 306,177.62 & 103,807.02 & 55,032.48 &     0.02 &       0.00 \\
FC     & 4,622,565.71          & 89.46 & 0.00 & 0.00 & 304,300.30 & 103,356.62 & 53,510.84 &     0.00 &       0.00 \\
PF     & 4,612,623.70          & 89.73 & 0.00 & 0.00 & 306,409.92 & 102,776.44 & 36,491.67 &     0.00 &       0.00 \\
MYO    & 4,479,188.64          & 100.00 & 8.70 & 0.04 & 311,851.24 & 105,793.15 & 21,110.39 &   141.39 & 825,616.04 \\
\bottomrule
\end{tabular}
\begin{tablenotes}
\footnotesize
\item \textit{Notes:} Values are averages over 42 independent replications of 1,000 evaluation days (after 500 warm-up days). ``Drop (\%)'' is the percentage of accepted orders subsequently dropped; ``Reloc. (\%)'' is the percentage of placed parcels relocated after initial placement.
\end{tablenotes}
\end{threeparttable}%
}
\end{table}

DBP achieves the highest average overall profit at $\$4{,}758{,}519.78$, outperforming H-AOP by $\$28{,}408.97$ ($+0.60\%$; this difference is statistically significant in a paired test, see Appendix~\ref{app:paired_test_dbp_haop}), the strongest rule-based heuristic (PRBF) by $\$121{,}770.59$ ($+2.63\%$), and the myopic benchmark (MYO) by $\$279{,}331.14$ ($+6.24\%$). H-AOP remains a clear second-best policy, earning $\$93{,}361.62$ ($+2.01\%$) more than PRBF. The four rule-based heuristics form a tight cluster with acceptance rates between $89.46\%$ and $89.73\%$ and zero post-acceptance drops; among them, PRBF and CFBF perform nearly identically and slightly ahead of FC and PF. Although PF achieves the lowest backup-preference cost among the non-myopic policies ($\$36{,}491.67$), prioritizing first-choice lockers forces greater upward size mismatch and lower revenue capture, leaving PF $\$24{,}125.49$ behind PRBF. MYO accepts all arrivals but drops $8.70\%$ of accepted orders, incurring $\$825{,}616.04$ in drop penalties and finishing last by a wide margin.

Comparing DBP and H-AOP highlights the operational value of forward-looking bid prices in a multi-size network. Although H-AOP accepts $1.02$ percentage points more orders than DBP ($93.73\%$ versus $92.71\%$), its profit is lower because it relies heavily on upward size upgrades, backup lockers, and reactive relocations to accommodate that extra volume. Consequently, H-AOP incurs $\$64{,}406.90$ more in holding costs ($\$383{,}316.04$ versus $\$318{,}909.14$), $\$16{,}915.68$ more in backup-preference penalties ($\$70{,}957.04$ versus $\$54{,}041.36$), $\$12{,}487.14$ more in drop costs ($\$13{,}635.64$ versus $\$1{,}148.50$), and $\$1{,}894.54$ more in relocation costs ($\$2{,}268.53$ versus $\$373.99$). By contrast, DBP's fluid dual values preserve larger compartments for larger parcels, keeping both post-acceptance drops ($0.01\%$) and relocations ($0.11\%$) negligible while capturing higher-margin demand. On the same hardware as the small instance, the total simulation time was around 8 hours.

\section{Discussion and Conclusion}
\label{sec:conclusion}

This paper studies dynamic capacity management in parcel-locker networks, integrating order admission, deadline-constrained placement, customer locker preferences, size compatibility, stochastic pickups, and intra-locker relocation. We formulate the problem as an infinite-horizon discounted MDP and develop DBP, a scalable policy that uses a finite-horizon fluid relaxation to estimate the marginal values of locker capacity and pending commitments. We also develop an approximate linear programming benchmark for small instances, use its structural insights to construct the scalable H-AOP heuristic, and translate DBP into validated if--then rules.

The computational results consistently favor forward-looking capacity control. In the small instance, DBP achieves the highest profit while maintaining a negligible post-acceptance drop rate. Its profit is within $5.15\%$ of an upper bound that holds for every policy, and this gap narrows as the system grows. Crediting expected future releases improves H-AOP and the rule-based heuristics, but DBP remains the most profitable policy without such a credit. The sensitivity analysis further shows that backup-locker flexibility is the dominant source of operational value, while intra-locker relocation adds a further, smaller gain for every policy that actively uses it, without extra capacity or any change for the customer.

DBP also performs best in the 50-locker GoLocker-inspired network, where ALP is computationally intractable. H-AOP accepts more requests but earns less profit because the additional volume produces greater holding, backup-placement, relocation, and drop costs. DBP instead protects scarce larger compartments and accepts requests according to their opportunity costs. These results show that maximizing acceptance alone is insufficient in a multi-size locker network.

A second finding is that DBP can be explained, and to a large extent executed, with a few observable quantities. The if--then rules were learned from one million simulated operating days, cross-validated, and compared with logistic regression, random forest, and gradient boosting. The most accurate of these models improves on the selected trees by at most 0.5 percentage points for admission and placement, so interpretability comes at a small cost in accuracy for these decisions. When simulated as a stand-alone policy, the rules earn a profit that is statistically indistinguishable from that of DBP at base and lower demand, and within 1.24\% of it when demand is 20\% higher. This translation addresses a common barrier to adopting optimization-based policies, namely that dual prices are difficult to communicate to operators. It can support training, auditing of automated decisions, and a fallback mode when the optimization model is unavailable. The rules do not replace DBP: relocation decisions are reproduced less closely, and the fixed thresholds lose value when demand increases, whereas bid prices adapt automatically. The thresholds were also estimated on the small instance, and extending the translation to larger networks with more compartment sizes is a natural next step.

Four managerial implications follow. First, admission decisions should account for both future capacity scarcity and expected pickups. The rules make this concrete: operators can monitor the backlog of large parcels relative to free large compartments and become selective only when it is high. Second, protecting flexible Medium, Large, and XL compartments from unnecessary size upgrades can be more valuable than pursuing higher immediate acceptance. Third, offering a nearby backup locker can substantially improve system performance, and intra-locker relocation complements it as a selective downsizing option that recovers larger compartments at low cost. Fourth, simple rules can be sufficient under stable demand, but their thresholds should be re-estimated, or DBP applied directly, when demand grows.

Several extensions remain valuable. Integrating locker-capacity control with vehicle routing, courier capacity, and stochastic transportation lead times would provide a richer representation of last-mile operations. Future work could also consider nonstationary demand, adaptive rule thresholds, online parameter learning, customer cancellations, pickup incentives, and nonlinear or hybrid reinforcement-learning approximations.

Another promising direction is the joint use of locker compartments for multiple transaction types. Approximately 3--4\% of the observed GoLocker compartment usage involved customer-deposited parcels subsequently collected by a shipping company, such as returns or outbound shipments. Their compartment release depends on carrier collection, which may follow scheduled or route-dependent patterns instead of the stochastic pickup process considered here. A multi-purpose model could jointly allocate capacity among inbound deliveries, returns, and outbound shipments with distinct release processes and service commitments.

Overall, the results indicate that state-dependent bid prices provide an interpretable and scalable mechanism for coordinating admission and reusable capacity in parcel-locker networks. The approach is particularly valuable when capacity is heterogeneous, customer flexibility is limited, and current assignments affect the ability to serve future demand.

\renewcommand{\refname}{References}
\bibliographystyle{elsarticle-harv}
\bibliography{references}

\appendix

\counterwithin{equation}{section}
\counterwithin{table}{section}
\counterwithin{figure}{section}
\counterwithin{algorithm}{section}
\renewcommand{\theHequation}{\thesection.\arabic{equation}}
\renewcommand{\theHtable}{\thesection.\arabic{table}}
\renewcommand{\theHfigure}{\thesection.\arabic{figure}}
\renewcommand{\theHalgorithm}{\thesection.\arabic{algorithm}}
\newpage
\section{Extension: Stochastic Transportation Lead Time}
\label{app:stochastic_lead_time}

The main formulation assumes that accepted orders become available for locker placement immediately after admission. This appendix extends the model to a stochastic transportation lead time between order acceptance and physical availability. The extension only modifies the pending-order state and its transitions; locker occupancy, size compatibility, relocation, and customer pickup are unchanged.

Let $\mathcal{H}=\{\underline H,\ldots,\overline H\}$ denote the support of the transportation lead time, which is assumed to be independent of service class, parcel size, and preference profile. Let $p_h$ denote the probability that an accepted order becomes available after $h$ periods, with $\sum_{h\in\mathcal{H}} p_h = 1$. The immediate-availability model in the main body corresponds to $p_0=1$.

\subsection{State and Admission}

In addition to the placeable pending-order state $b_{gm\omega\tau,t}$, we introduce an in-transit state $c_{gm\omega\tau h,t}$, which denotes the number of accepted orders of type $(g,m,\omega)$ that have remaining delivery time $\tau$ and remaining transportation lead time $h$ at the beginning of period $t$. Orders in $c$ have been accepted but are not yet physically available, so only orders in $b$ are eligible for placement. The state becomes $s_t=(n_t,b_t,c_t,\xi_t)$.

The admission and rejection balance remains unchanged. After an order is accepted, its lead time is realized according to $\{p_h\}_{h\in\mathcal{H}}$. Let $\alpha^h_{gm\omega,t}$ denote the number of accepted orders of type $(g,m,\omega)$ that realize lead time $h$, with $\sum_{h\in\mathcal{H}}\alpha^h_{gm\omega,t}=\alpha_{gm\omega,t}$. Conditional on $\alpha_{gm\omega,t}$, this vector follows a multinomial distribution with probabilities $p_h$. Newly accepted orders with zero lead time enter the placeable pending state immediately, while those with positive lead time enter the in-transit state:
\begin{align}
\bar b_{gm\omega\tau,t}
&=
b_{gm\omega\tau,t}
+
\mathbb{I}\{\tau=\Delta_g\}
\mathbb{I}\{0\in\mathcal{H}\}
\alpha^0_{gm\omega,t},
\\
\bar c_{gm\omega\tau h,t}
&=
c_{gm\omega\tau h,t}
+
\mathbb{I}\{\tau=\Delta_g\}
\alpha^h_{gm\omega,t},
\qquad h\in\mathcal{H},\ h>0.
\end{align}

\subsection{Placement, Deadlines, and Transitions}

The placement limit \eqref{eq:placement_pending_limit} and the deadline-or-drop constraint \eqref{eq:deadline_or_drop} continue to apply to the placeable state $\bar b$. For in-transit orders that reach their deadline before becoming physically available, placement is impossible. We therefore define an additional drop variable
\begin{align}
d^c_{gm\omega h,t}
=
\bar c_{gm\omega,1,h,t},
\qquad
\forall g,m,\omega,\ h>0.
\end{align}
After placement and dropping, the post-decision placeable state $\tilde b$ follows \eqref{eq:post_decision_pending}, and the post-decision in-transit state is
\begin{align}
\tilde c_{gm\omega\tau h,t}
=
\bar c_{gm\omega\tau h,t}
-
\mathbb{I}\{\tau=1\}d^c_{gm\omega h,t}.
\end{align}
Orders that remain placeable but unplaced lose one period of remaining delivery time, in-transit orders with one remaining lead-time period become placeable, and the remaining orders stay in transit:
\begin{align}
b_{gm\omega,\tau-1,t+1}
&=
\tilde b_{gm\omega\tau,t}
+
\tilde c_{gm\omega\tau,1,t},
&&
\tau=2,\ldots,\Delta_g,
\\
c_{gm\omega,\tau-1,h-1,t+1}
&=
\tilde c_{gm\omega\tau h,t},
&&
\tau=2,\ldots,\Delta_g,\ h=2,\ldots,\overline H.
\end{align}

\subsection{Reward and Implications for the MDP}

The reward function is unchanged except that the drop penalty also covers in-transit orders that expire before they become available:
\begin{align}
\sum_{g,m,\omega}
\zeta_{gm}d_{gm\omega,t}
+
\sum_{g,m,\omega}
\sum_{\substack{h\in\mathcal{H}:\\ h>0}}
\zeta_{gm}d^c_{gm\omega h,t}.
\end{align}
The action vector is augmented to $A_t=(\alpha_t,\beta_t,y_t,z_t,d_t,d^c_t)$. The extension primarily shifts the timing of capacity consumption and does not alter the fundamental trade-off between accepting current demand and preserving future locker capacity. Transportation time can also be used to set placement priorities: if two similar orders become available at the same time, the one that has spent more time in transportation has higher priority.

\section{Dynamic Bid-Price Policy}
\label{app:dbp_algorithm}

Algorithm~\ref{alg:bid_price_policy} summarizes the daily decision procedure of the Dynamic Bid-Price Policy (DBP) described in Section~\ref{sec:methodology}. At each decision epoch, DBP solves the horizon-$H$ deterministic fluid relaxation initialized at the observed post-removal state, extracts the first-period capacity and pending-commitment bid prices, and applies the sequential admission, downsizing relocation, and placement rules.

\begin{algorithm}[H]
\footnotesize
\caption{Dynamic Bid-Price Policy (DBP)}
\label{alg:bid_price_policy}
\begin{algorithmic}[1]
\Require State $s=(n,b,\xi)$, lookahead horizon $H$
\Ensure Decisions $(\alpha,\beta,y,z,d)$

\State Compute post-removal occupancy $\hat n$ and post-removal free capacity $\hat f$.
\State Solve the horizon-$H$ deterministic fluid relaxation initialized at $(\hat n,b,\xi)$.
\State Extract first-period capacity bid prices $\pi_{ku}$ and pending-commitment values $\varphi_{gm\omega\tau}$ (with $\varphi_{gm\omega 1}=\zeta_{gm}$).
\State Initialize planned state $(n^p,F^p,b^p)\leftarrow(\hat n,\hat f,b)$ and initialize $(\alpha,\beta,y,z,d)$ to zero.

\vspace{0.3em}
\Statex \textbf{Bid-price admission}
\State Compute admission surplus $S^\alpha_{gm\omega}$ for all arrival types $(g,m,\omega)$ using \eqref{eq:admission_surplus}.
\State Sort arrival types in decreasing order of $S^\alpha_{gm\omega}$.
\For{each arrival type $(g,m,\omega)$ with $\xi_{gm\omega}>0$ in sorted order}
    \If{$S^\alpha_{gm\omega}\ge 0$}
        \State Accept all $\xi_{gm\omega}$ arrivals: set $\alpha_{gm\omega}\leftarrow\xi_{gm\omega}$ and $b^p_{gm\omega,\Delta_g}\leftarrow b^p_{gm\omega,\Delta_g}+\xi_{gm\omega}$.
    \Else
        \State Reject all $\xi_{gm\omega}$ arrivals: set $\beta_{gm\omega}\leftarrow\xi_{gm\omega}$.
    \EndIf
\EndFor

\vspace{0.3em}
\Statex \textbf{Proactive downsizing relocation}
\State Compute relocation surplus $S^z_{kuu'gma}$ for all feasible downsizing moves $(k,u,u',g,m,a)$ with $m\le u'<u$ using \eqref{eq:relocation_surplus}.
\State Perform positive-surplus downsizing relocations ($S^z_{kuu'gma}>0$) in decreasing order of $S^z_{kuu'gma}$, subject to origin occupancy $n^p_{kugma}>0$ and destination capacity $F^p_{ku'}>0$, updating $z$, $n^p$, and $F^p$.

\vspace{0.3em}
\Statex \textbf{Placement and deadline dropping}
\State Sort pending orders in $b^p$ by increasing remaining placement time $\tau$, breaking ties by decreasing parcel size $m$ and service priority $g$.
\For{each pending order $(g,m,\omega,\tau)$ in sorted order}
    \If{there exists feasible free capacity $(k,u)$ with $k\in\{k^1(\omega),k^2(\omega)\}$, $u\ge m$, and $F^p_{ku}>0$}
        \State Select $(k^*,u^*)$ minimizing bid-price placement cost using \eqref{eq:bid_price_placement_rule}.
        \State Place the order; update $y_{k^*u^*gm\omega\tau}$, $n^p$, $F^p$, and $b^p$.
    \ElsIf{$\tau=1$}
        \State Drop the due order; update $d_{gm\omega}$ and $b^p$.
    \EndIf
\EndFor

\State Return $(\alpha,\beta,y,z,d)$.
\end{algorithmic}
\end{algorithm}

\section{Pseudocode for Heuristic Benchmark Policies}
\label{app:heuristic_pseudocode}

\subsection{Common Admission and Placement Routines}

\begin{algorithm}[H]
\footnotesize
\caption{Current Exact-Capacity Admission}
\label{alg:current_exact_admission}
\begin{algorithmic}[1]
\Require Current occupancy $n$, pending orders $b$, arrivals $\xi$, optional priority order $\mathcal{O}$
\State Compute current active occupancy after removals.
\State Compute current free capacity $F_{ku}$ for each locker $k$ and compartment size $u$.
\For{each parcel size $m$}
    \State Compute exact-size free capacity:
    \[
    F^{\mathrm{exact}}_m \gets \sum_{k\in\mathcal K} F_{km}.
    \]
    \State Compute existing pending orders of exact size $m$.
    \State Set remaining admission capacity for size $m$ equal to exact-size free capacity minus exact-size pending demand.
\EndFor
\State Initialize post-admission pending state $\bar b \gets b$.
\For{each arrival type $(g,m,\omega)$ in priority order $\mathcal{O}$}
    \State Accept as many arrivals as possible subject to the remaining exact-size capacity for size $m$.
    \State Reject the remaining arrivals of that type.
    \State Add accepted orders to $\bar b_{gm\omega,\Delta_g}$.
\EndFor
\State \Return acceptance decisions $\alpha$, rejection decisions $\beta$, and post-admission pending state $\bar b$.
\end{algorithmic}
\end{algorithm}

\begin{algorithm}[H]
\footnotesize
\caption{Current Compatible-Capacity Admission}
\label{alg:current_compatible_admission}
\begin{algorithmic}[1]
\Require Pending orders $b$, arrivals $\xi$, current free capacity $F$, optional priority order $\mathcal{O}$
\State Initialize virtual remaining capacity $\widehat F \gets F$.
\State Initialize post-admission pending state $\bar b \gets b$.
\State Convert existing pending orders into a list and sort by increasing $\tau$, decreasing $m$, and then service priority.
\For{each existing pending order $(g,m,\omega,\tau)$}
    \State Virtually reserve the smallest compatible compartment size $u\ge m$ with available virtual capacity.
\EndFor
\For{each arrival type $(g,m,\omega)$ in priority order $\mathcal{O}$}
    \For{each arrival of this type}
        \If{there exists a compatible virtual compartment $u\ge m$}
            \State Reserve the smallest such compatible compartment.
            \State Accept the arrival and add it to $\bar b_{gm\omega,\Delta_g}$.
        \Else
            \State Reject the arrival.
        \EndIf
    \EndFor
\EndFor
\State \Return acceptance decisions $\alpha$, rejection decisions $\beta$, and post-admission pending state $\bar b$.
\end{algorithmic}
\end{algorithm}

\begin{algorithm}[H]
\footnotesize
\caption{Capacity-First Best-Fit Placement Rule}
\label{alg:best_fit_placement}
\begin{algorithmic}[1]
\Require Pending order $(g,m,\omega,\tau)$ and current free capacity $F$
\State Identify all feasible pairs $(k,u)$ such that $u\ge m$ and $F_{ku}>0$.
\If{no feasible pair exists}
    \State \Return no placement.
\Else
    \State Select a pair minimizing compartment-size mismatch $u-m$.
    \State Break ties by preference penalty $\psi^B_{gm}$ and then by fixed locker order.
    \State \Return selected pair $(k,u)$.
\EndIf
\end{algorithmic}
\end{algorithm}

\begin{algorithm}[H]
\footnotesize
\caption{Reactive Relocation Rule}
\label{alg:reactive_relocation}
\begin{algorithmic}[1]
\Require Pending order $(g,m,\omega,\tau)$, current occupancy, free capacity $F$
\For{each locker $k$}
    \For{each compatible compartment size $u\ge m$}
        \If{no compartment of size $u$ is free}
            \State Search for a smaller parcel currently occupying size $u$.
            \State Search for a smaller compatible destination $u'<u$ with free capacity.
            \If{such a parcel and destination exist}
                \State Move the smaller parcel from $u$ to $u'$.
                \State \Return the freed pair $(k,u)$ for the current pending order.
            \EndIf
        \EndIf
    \EndFor
\EndFor
\State \Return no relocation.
\end{algorithmic}
\end{algorithm}

\begin{algorithm}[H]
\footnotesize
\caption{Proactive Downsizing Rule}
\label{alg:proactive_downsize}
\begin{algorithmic}[1]
\Require Current occupancy and free capacity $F$
\For{each locker $k$}
    \For{each compartment size $u$ from largest to smallest}
        \For{each active parcel of size $m<u$ occupying compartment size $u$}
            \State Identify smaller compatible sizes $u'<u$ with free capacity.
            \If{such a size exists and relocation cost $\kappa_{kuu'}$ is below the threshold}
                \State Move the parcel to the smallest feasible destination $u'$.
                \State Update occupancy and free capacity.
            \EndIf
        \EndFor
    \EndFor
\EndFor
\end{algorithmic}
\end{algorithm}

\subsection{First-Compatible Exact-Fit Policy}

\begin{algorithm}[H]
\footnotesize
\caption{First-Compatible Exact-Fit Policy (FC)}
\label{alg:fc_policy}
\begin{algorithmic}[1]
\Require State $(n,b,\xi)$
\State Apply Algorithm~\ref{alg:current_exact_admission} using the default request-type order.
\State Compute post-removal occupancy and current free capacity.
\State Convert post-admission pending orders into an order list.
\State Sort pending orders by increasing $\tau$, then service class, parcel size, and preference profile.
\For{each pending order $(g,m,\omega,\tau)$}
    \State Search lockers $k \in \{k^1(\omega),k^2(\omega)\}$ in fixed order for a free compartment of exact size $u=m$.
    \If{an exact-size compartment is available}
        \State Place the parcel in that compartment.
    \Else
        \State Leave the order pending.
    \EndIf
\EndFor
\State No relocation is performed.
\State \Return admission, placement, and relocation decisions.
\end{algorithmic}
\end{algorithm}

\subsection{Capacity-First Best-Fit Policy}

\begin{algorithm}[H]
\footnotesize
\caption{Capacity-First Best-Fit Policy (CFBF)}
\label{alg:cfbf_policy}
\begin{algorithmic}[1]
\Require State $(n,b,\xi)$
\State Compute post-removal occupancy and current free capacity.
\State Define admission priority: larger parcel sizes first, then premium class, then preference profile.
\State Apply Algorithm~\ref{alg:current_compatible_admission} using the admission priority and best-fit virtual reservation.
\State Convert post-admission pending orders into an order list.
\State Sort pending orders by increasing $\tau$, decreasing parcel size, service class, and preference profile.
\For{each pending order $(g,m,\omega,\tau)$}
    \State Apply Algorithm~\ref{alg:best_fit_placement}.
    \If{a feasible placement is found}
        \State Place the parcel.
    \Else
        \State Apply Algorithm~\ref{alg:reactive_relocation}.
        \If{reactive relocation frees a compatible compartment}
            \State Place the current parcel in the freed compartment.
        \Else
            \State Leave the order pending.
        \EndIf
    \EndIf
\EndFor
\State \Return admission, placement, and relocation decisions.
\end{algorithmic}
\end{algorithm}

\subsection{Preference-First Policy}

\begin{algorithm}[H]
\footnotesize
\caption{Preference-First Policy (PF)}
\label{alg:pf_policy}
\begin{algorithmic}[1]
\Require State $(n,b,\xi)$
\State Compute post-removal occupancy and current free capacity.
\State Define admission priority: premium class first, then smaller parcel sizes, then preference profile.
\State Apply Algorithm~\ref{alg:current_compatible_admission} using this priority and best-fit virtual reservation.
\State Convert post-admission pending orders into an order list.
\State Sort pending orders by service class, increasing $\tau$, decreasing parcel size, and preference profile.
\For{each pending order $(g,m,\omega,\tau)$}
    \State Identify compatible locker-compartment pairs.
    \If{a feasible pair exists}
        \State Select the pair minimizing preference penalty $\psi^B_{gm}$.
        \State Break ties using compartment-size mismatch $u-m$ and fixed locker order.
        \State Place the parcel.
    \Else
        \State Leave the order pending.
    \EndIf
\EndFor
\State Apply Algorithm~\ref{alg:proactive_downsize} as a preference-neutral downsizing phase.
\State \Return admission, placement, and relocation decisions.
\end{algorithmic}
\end{algorithm}

\subsection{Proactive Relocation Best-Fit Policy}

\begin{algorithm}[H]
\footnotesize
\caption{Proactive Relocation Best-Fit Policy (PRBF)}
\label{alg:prbf_policy}
\begin{algorithmic}[1]
\Require State $(n,b,\xi)$
\State Compute post-removal occupancy and current free capacity.
\State Apply Algorithm~\ref{alg:proactive_downsize} before admission.
\State Define admission priority: premium class first, then larger parcel sizes, then preference profile.
\State Apply Algorithm~\ref{alg:current_compatible_admission} using this priority and best-fit virtual reservation.
\State Convert post-admission pending orders into an order list.
\State Sort pending orders by increasing $\tau$, decreasing parcel size, service class, and preference profile.
\For{each pending order $(g,m,\omega,\tau)$}
    \State Apply Algorithm~\ref{alg:best_fit_placement}.
    \If{a feasible placement is found}
        \State Place the parcel.
    \Else
        \State Leave the order pending.
    \EndIf
\EndFor
\State \Return admission, placement, and relocation decisions.
\end{algorithmic}
\end{algorithm}

\subsection{H-AOP Benchmark}\label{H_AOP_alg}

\subsubsection{Adjusted AOP Coefficients Underlying H-AOP}
\label{app:haop_coefficients}

H-AOP is motivated by the adjusted AOP placement and relocation coefficients in
\eqref{eq:y_adj_reduced_compact} and \eqref{eq:z_adj_compact}. These coefficients combine immediate operating costs with approximate downstream value and measure the standalone attractiveness of each action in the small base instance, before capacity interactions with other actions are considered.

\begin{figure}[htbp]
    \centering
    \includegraphics[width=1\linewidth]{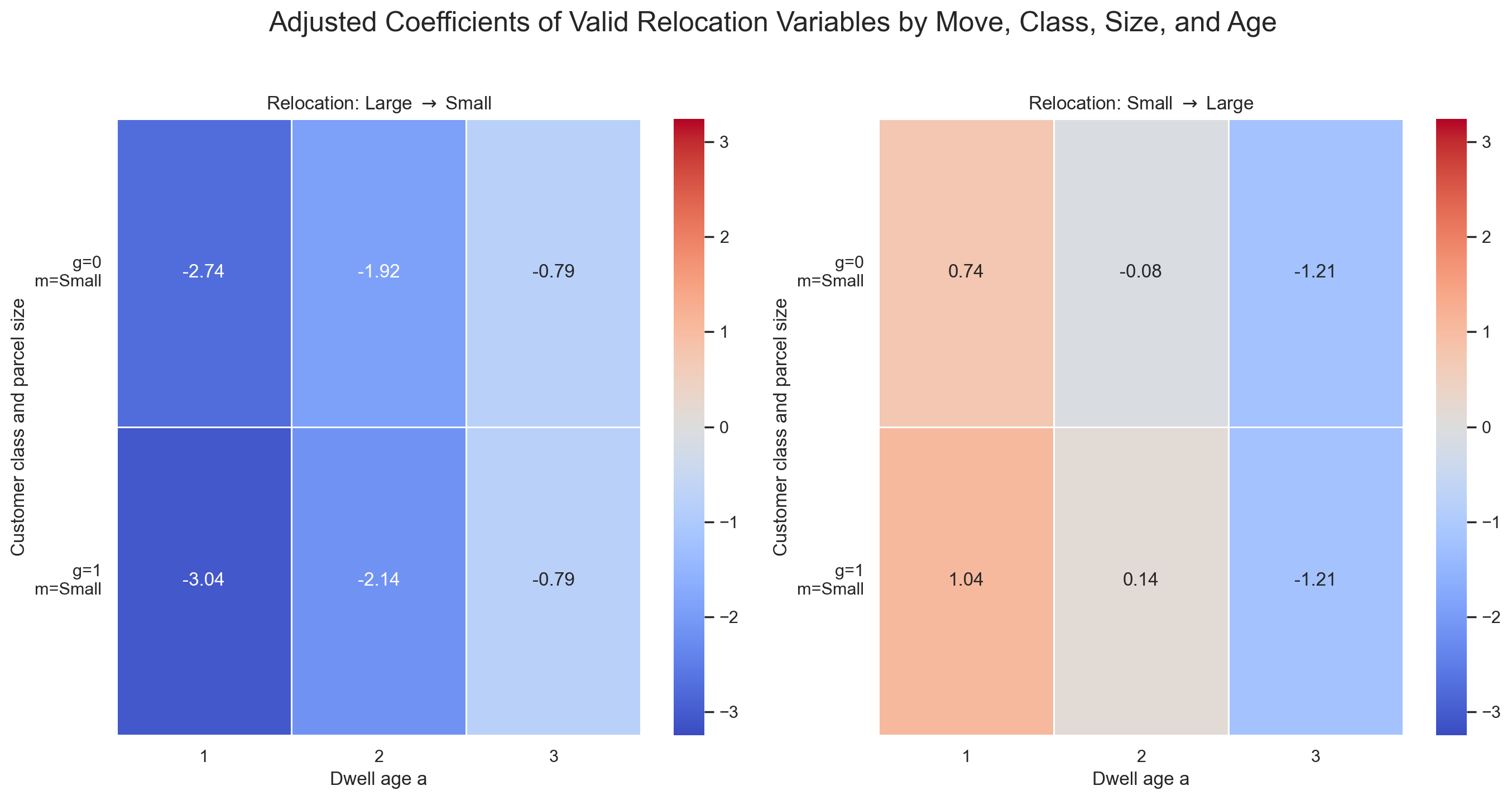}
    \caption{Adjusted coefficients corresponding to relocation decisions for the small base instance.}
    \label{fig:reloc_adj_plot}
\end{figure}

\begin{figure}[htbp]
    \centering
    \includegraphics[width=1\linewidth]{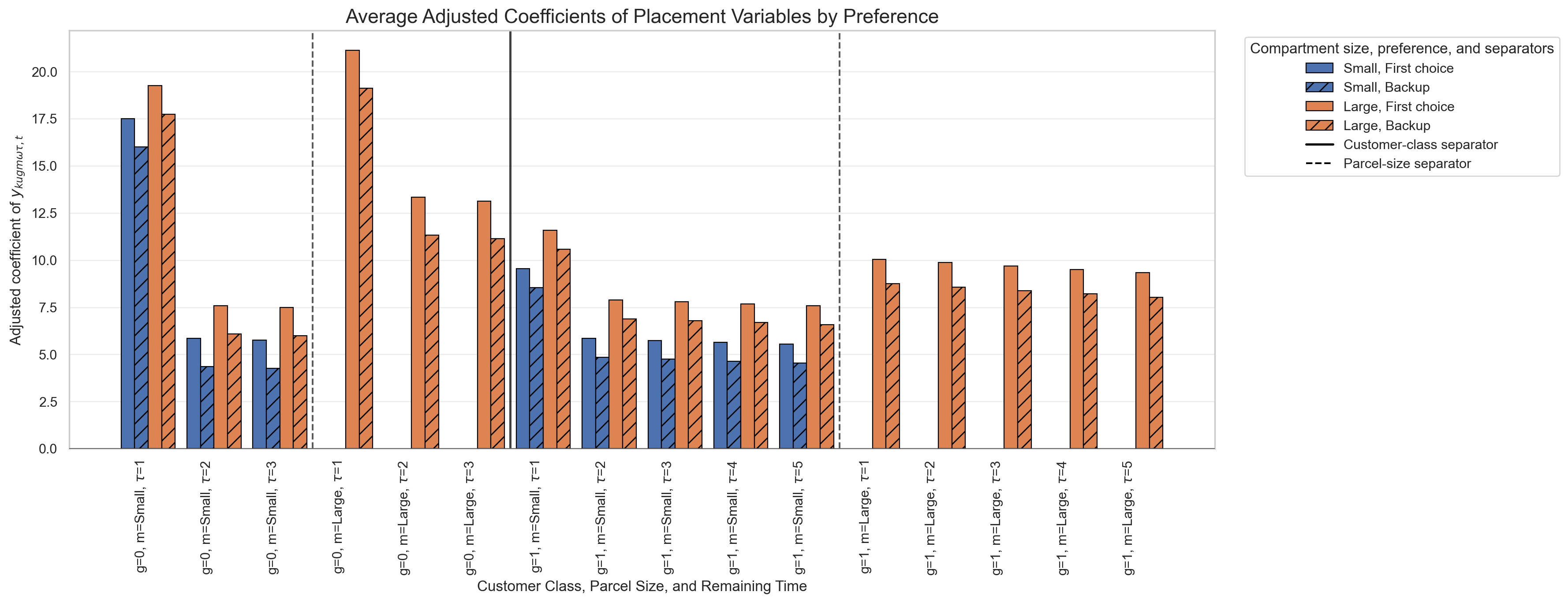}
    \caption{Adjusted coefficients corresponding to placement decisions for the small base instance.}
    \label{fig:adj_coef_place_plot}
\end{figure}

Figure~\ref{fig:adj_coef_place_plot} shows that placement is most valuable when one period remains before the deadline ($\tau=1$), especially for premium requests ($g=0$). For the same class and remaining time, large parcels generally have higher coefficients than small parcels, the exception being standard requests with $\tau=1$. A first-choice locker is always preferred to a backup locker for the same compartment size. For small parcels, however, the coefficient of a large compartment exceeds that of a small compartment by approximately $1.7$--$2.1$, which is more than the difference between a first-choice and a backup locker. Viewed in isolation, AOP therefore favors placing small parcels in large compartments, and it does so for $24.7\%$ of small-parcel placements in the simulation.

Figure~\ref{fig:reloc_adj_plot} shows a related pattern for relocation. Moving a small parcel from a small to a large compartment has a positive coefficient for newly placed parcels ($a=1$), a coefficient close to zero at $a=2$, and a negative coefficient at $a=3$. All downsizing coefficients ($\text{Large}\to\text{Small}$) are negative, ranging from approximately $-3.0$ to $-0.8$, and are least negative at $a=3$. Downsizing is thus not attractive on its own. It can still be optimal in the full action problem, because releasing a large compartment may allow a large parcel to be placed, and the placement coefficients of large parcels ($9.3$--$21.1$) are well above the cost of the move. The simulated AOP decisions are consistent with this interaction: $97\%$ of its relocations are downsizing moves.

These observations motivate the H-AOP rules as follows. From the placement coefficients, H-AOP adopts the priority for orders with shorter remaining placement times and for larger parcels, the penalty for backup lockers, and the use of larger compartments for small parcels. It restricts this last option to cases in which exact-size capacity is unavailable or larger compartments are in surplus. This restriction is a deliberate departure from the standalone coefficients, which do not account for the large parcels that may compete for the same compartment. For relocation, H-AOP uses downsizing to release large compartments, in line with the simulated AOP decisions rather than the sign of the standalone coefficients. It also allows a limited form of upward relocation, in line with the positive or near-zero coefficients at $a\le 2$: at most one parcel with dwell age $a\le 2$ is moved per day, and only when exact-size capacity is tight and the larger compartment is in surplus.

\subsubsection{H-AOP Algorithm}

\begin{algorithm}[H]
\scriptsize
\caption{AOP-Inspired Heuristic Policy (H-AOP)}
\label{alg:haop_policy}
\begin{algorithmic}[1]
\Require Occupancy state $n$, pending-order state $b$, arrival vector $\xi$
\State Initialize $\alpha,\beta,y,z,d$.
\State Remove expired parcels and compute active occupancy $\hat n$ and free capacity $F$.

\State \textbf{Initial admission.}
\State Sort arrival types by service priority, decreasing parcel size, and preference profile.
\State Reserve compatible capacity in $F$ for existing pending orders, using smallest compatible sizes first.
\State Admit new arrivals while compatible reserved capacity is available; update $\alpha,\beta,\bar b$.

\State \textbf{Proactive downsizing.} Move oversized parcels $(u>m)$ to the smallest available compatible size $u'<u$, subject to the daily downsizing limit.

\State \textbf{Controlled upward relocation.} If exact-size capacity is tight and a larger size is in surplus, move up at most one parcel with $a\le 2$.

\State \textbf{Placement of admitted and pending orders.}
\State Form order list from $\bar b$ and sort by $(\tau,-m,g,\omega)$.
\For{each order $(g,m,\omega,\tau)$}
    \If{$\tau$ is near-due or compatible capacity is available}
        \State Construct $\mathcal C(g,m,\omega,\tau)=\{(k,u): k \in \{k^1(\omega),k^2(\omega)\}, u\ge m,\;F_{ku}>0\}$.
        \State Score each $(k,u)\in\mathcal C$ by
        \[
        S_{ku}
        =
        -w_\psi \psi^B_{gm}
        -
        w_m(u-m)
        +
        w_u\mathbf 1\{u>m \text{ and } u \text{ is surplus}\}.
        \]
        \State Select the feasible pair with maximum $S_{ku}$, allowing $u>m$ only if exact capacity is unavailable or $u$ is surplus.
        \If{no scored pair is selected but compatible capacity exists}
            \State Use capacity-first best-fit fallback.
        \EndIf
        \If{no placement is available}
            \State Attempt limited reactive downsizing to free a compatible compartment.
        \EndIf
        \If{a location is found}
            \State Place the order; update $y,\bar b,\hat n,F$.
        \EndIf
    \EndIf
\EndFor

\State \textbf{Same-day top-up.}
\For{previously rejected arrivals in H-AOP priority order}
    \If{the order can be placed immediately using current compatible capacity}
        \State Accept and place it; update $\alpha,\beta,y,\bar b,\hat n,F$.
    \EndIf
\EndFor

\State \textbf{Future-release top-up.}
\State Compute release budgets $B^{\mathrm{rel}}_{ku,h}$ for all $k,u,h$.
\For{previously rejected arrivals in revenue-priority order}
    \If{$\exists u\ge m$ with $B^{\mathrm{rel}}_{ku,\Delta_g}\ge 1$}
        \State Accept the order and keep it pending; update $\alpha,\beta,\bar b$.
        \State Reduce the selected compatible release budget by one unit.
    \EndIf
\EndFor

\State \Return $\alpha,\beta,y,z,d,\tilde n,\tilde b$.
\end{algorithmic}
\end{algorithm}

\subsubsection{Future-Release Top-Up}
\label{app:release_topup}

This appendix details the future-release top-up of Section~\ref{subsubsubsec:future_release_topup}, which applies to H-AOP and the four rule-based policies. The top-up accepts a limited number of rejected orders that cannot be placed today but are likely to become placeable before their deadlines. The release credit $\rho$ in \eqref{eq:future_release_budget} scales the expected number of compartments released within $h$ periods. For example, a compartment holding a premium parcel at dwell age $a=1$ in the small base instance is released within two periods with probability $1-(0.3)(0.2)=0.94$. It adds $0.94$ units to the two-period budget under $\rho=1$, $0.47$ units under $\rho=0.5$, and nothing under $\rho=0$. Larger values of $\rho$ thus admit more orders but rely more heavily on pickups that may not occur.

The budgets are computed from the planned post-placement occupancy at the time the top-up is evaluated. Existing pending commitments reserve units first, and only requests with a deadline of at least two periods are then reconsidered. Because the budgets are cumulative, accepting an order with deadline $\Delta_g$ also reduces the available budget for all longer horizons:
\begin{align}
B^{\mathrm{rel}}_{kuh}
\leftarrow
B^{\mathrm{rel}}_{kuh} - 1,
\qquad
h = \Delta_g, \ldots, \max_{g' \in \mathcal{G}} \Delta_{g'}.
\label{eq:haop_release_budget_update}
\end{align}
The accepted order is added to the pending state and placed in a subsequent period when compatible capacity becomes available. Thus, unlike same-day top-up, future-release top-up creates a pending commitment, and $\rho$ controls the extent of this overbooking.

\section{Performance Metric Definitions}
\label{app:performance_metrics}

This appendix defines the performance metrics used in the numerical experiments. Let $\mathcal T^{\mathrm{eval}}$ denote the set of evaluation periods in a replication, and let $T=|\mathcal T^{\mathrm{eval}}|$. Unless stated otherwise, sums run over all evaluation periods and all values of the listed indices, with $a\in\mathcal A^+$ and $\tau\in\mathcal T_g$.

\paragraph{Admission.}
The overall acceptance rate and the rejection rate for parcel size $m$ are
\begin{align}
\mathrm{Acceptance\ Rate}
=
\frac{\sum_{t,g,m,\omega}\alpha_{gm\omega,t}}{\sum_{t,g,m,\omega}\xi_{gm\omega,t}},
\qquad
\mathrm{Rejection\ Rate}_{m}
=
\frac{\sum_{t,g,\omega}\beta_{gm\omega,t}}{\sum_{t,g,\omega}\xi_{gm\omega,t}}.
\label{eq:metric_acceptance_rate}
\end{align}

\paragraph{First-choice placement.}
For service class $g$, the percentage of placed parcels assigned to the first-choice locker is
\begin{align}
\mathrm{FirstPref}_{g}
=
100\,
\frac{\sum_{t,u,m,\omega,\tau}y_{k^1(\omega)ugm\omega\tau,t}}{\sum_{t,k,u,m,\omega,\tau}y_{kugm\omega\tau,t}}.
\label{eq:metric_first_preference_by_class}
\end{align}

\paragraph{Overall profit.}
Profit equals admission revenue minus holding, removal, relocation, preference, and drop costs. These components correspond, in this order, to the six terms of the one-period reward \eqref{eq:one_period_reward}, summed without discounting over the evaluation periods:
\begin{align}
\mathrm{Overall\ Profit}
={}&
\sum_{t,g,m,\omega} r_{gm}\alpha_{gm\omega,t}
-
\sum_{t,k,u,g,m,a}\eta_{ku}\tilde n_{kugma,t}
-
\sum_{t,k,u,g,m}\delta_{gm}w_{kugm,t}
\nonumber\\
&-
\sum_{t,k,u,u',g,m,a}\kappa_{kuu'}z_{kuu'gma,t}
-
\sum_{t,u,g,m,\omega,\tau}\psi^B_{gm}y_{k^2(\omega)ugm\omega\tau,t}
-
\sum_{t,g,m,\omega}\zeta_{gm}d_{gm\omega,t}.
\label{eq:metric_overall_profit}
\end{align}

\paragraph{Drop rate after acceptance.}
Reliability is measured by the drop cost above and by the drop rate, $100\sum_{t,g,m,\omega}d_{gm\omega,t}/\sum_{t,g,m,\omega}\alpha_{gm\omega,t}$, which is the percentage of accepted orders that are dropped.

\paragraph{Occupancy rate.}
For each locker $k$ and compartment size $u$, the average post-placement active occupancy rate is
\begin{align}
\mathrm{Occupancy\ Rate}_{ku}
=
\frac{1}{T\,C_{ku}}
\sum_{t,g,m,a}\tilde n_{kugma,t}.
\label{eq:metric_occupancy_rate}
\end{align}

\paragraph{Relocation events per placed parcel.}
The relocation percentage is the total number of relocation moves divided by the total number of placements:
\begin{align}
\mathrm{Relocated\ Parcels\ \%}
=
100\,
\frac{\sum_{t,k,u,u'\ne u,g,m,a}z_{kuu'gma,t}}{\max\{1,\sum_{t,k,u,g,m,\omega,\tau}y_{kugm\omega\tau,t}\}}.
\label{eq:metric_relocated_parcels_percentage}
\end{align}
Because the simulation state is aggregate and does not track parcel identities, this metric should be interpreted as relocation events per placed parcel rather than the percentage of unique parcels relocated.

\section{Sensitivity Analysis}\label{app:sensitivity_analysis}

\begin{table}[H]
\centering
\scriptsize
\setlength{\tabcolsep}{2.6pt}
\begin{threeparttable}
\caption{Policy performance and cost breakdown by configuration (30 replications)}
\label{tab:small-s2-configs-costs}
\begin{tabular}{ll rrrrrrrr}
\toprule
\textbf{Policy} & \textbf{Config.} & \textbf{Profit (\$)} & \textbf{Acc. (\%)} & \textbf{Drop (\%)} & \textbf{Hold. (\$)} & \textbf{Remov. (\$)} & \textbf{Pref. (\$)} & \textbf{Reloc. (\$)} & \textbf{Drop Cost (\$)} \\
\midrule
\multirow{4}{*}{DBP}   & $P_0R_0$ & 122,256.69 & 95.77 & 4.35 & 17,650.55 & 283.24 &     0.00 &   0.00 & 8,673.20 \\
                       & $P_0R_1$ & 122,363.45 & 95.80 & 4.32 & 17,658.30 & 282.61 &     0.00 &  21.46 & 8,580.70 \\
                       & $P_1R_0$ & 125,940.42 & 95.02 & 0.18 & 18,265.34 & 290.79 & 2,684.29 &   0.00 &   344.80 \\
                       & $P_1R_1$ & \textbf{126,026.91} & 95.03 & 0.16 & 18,264.54 & 289.49 & 2,677.61 &  14.21 &   297.70 \\
\midrule
\multirow{4}{*}{H-AOP} & $P_0R_0$ & 119,499.62 & 86.28 & 0.21 & 16,713.77 & 255.36 &     0.00 &   0.00 &   423.75 \\
                       & $P_0R_1$ & 119,710.31 & 86.65 & 0.17 & 16,761.07 & 256.64 &     0.00 & 407.36 &   345.30 \\
                       & $P_1R_0$ & 122,607.75 & 90.33 & 0.01 & 17,525.41 & 274.30 & 2,604.25 &   0.00 &    11.15 \\
                       & $P_1R_1$ & 123,174.15 & 91.03 & 0.01 & 17,622.34 & 272.90 & 2,636.43 & 320.68 &    11.65 \\
\midrule
\multirow{4}{*}{CFBF}  & $P_0R_0$ & 114,128.95 & 81.37 & 0.01 & 15,623.41 & 246.65 &     0.00 &   0.00 &    22.70 \\
                       & $P_0R_1$ & 114,397.98 & 81.56 & 0.01 & 15,642.25 & 246.29 &     0.00 &  54.86 &    23.20 \\
                       & $P_1R_0$ & 120,114.66 & 87.28 & 0.00 & 16,742.89 & 262.99 & 2,181.71 &   0.00 &     0.00 \\
                       & $P_1R_1$ & 120,231.83 & 87.40 & 0.00 & 16,757.63 & 263.28 & 2,207.18 &  42.39 &     1.30 \\
\midrule
\multirow{4}{*}{PRBF}  & $P_0R_0$ & 114,347.41 & 81.43 & 0.01 & 15,624.32 & 246.39 &     0.00 &   0.00 &    22.70 \\
                       & $P_0R_1$ & 114,344.98 & 81.43 & 0.01 & 15,624.21 & 246.31 &     0.00 &   0.00 &    23.35 \\
                       & $P_1R_0$ & 120,185.86 & 87.31 & 0.00 & 16,742.64 & 262.96 & 2,180.61 &   0.00 &     0.00 \\
                       & $P_1R_1$ & 120,182.14 & 87.31 & 0.00 & 16,742.34 & 262.86 & 2,180.32 &   0.00 &     1.30 \\
\midrule
\multirow{4}{*}{PF}    & $P_0R_0$ & 113,646.94 & 81.59 & 0.02 & 15,640.46 & 244.36 &     0.00 &   0.00 &    26.80 \\
                       & $P_0R_1$ & 113,643.08 & 81.59 & 0.02 & 15,640.91 & 244.46 &     0.00 &   0.00 &    27.45 \\
                       & $P_1R_0$ & 119,664.27 & 87.37 & 0.00 & 16,797.46 & 260.06 & 1,814.60 &   0.00 &     4.75 \\
                       & $P_1R_1$ & 119,659.84 & 87.37 & 0.00 & 16,797.50 & 259.99 & 1,814.72 &   0.00 &     7.35 \\
\midrule
\multirow{4}{*}{FC}    & $P_0R_0$ & 111,597.74 & 78.26 & 0.02 & 14,838.23 & 239.19 &     0.00 &   0.00 &    25.45 \\
                       & $P_0R_1$ & 111,595.53 & 78.26 & 0.02 & 14,838.41 & 239.28 &     0.00 &   0.00 &    26.10 \\
                       & $P_1R_0$ & 118,553.14 & 85.02 & 0.00 & 16,172.29 & 254.08 & 2,060.46 &   0.00 &     1.00 \\
                       & $P_1R_1$ & 118,550.44 & 85.01 & 0.00 & 16,172.34 & 254.08 & 2,060.27 &   0.00 &     2.30 \\
\bottomrule
\end{tabular}
\begin{tablenotes}
\footnotesize
\item \textit{Notes:} $P_0$ ($P_1$) restricts (allows) backup-locker placement; $R_0$ ($R_1$) disables (enables) relocation. ``Drop (\%)'' is the post-acceptance drop rate; MYO and AOP are excluded (30-replication averages). Minor $R_0$ vs.\ $R_1$ differences for non-relocating policies reflect different initial post-warm-up states generated under the DBP warm-up policy.
\end{tablenotes}
\end{threeparttable}
\end{table}

\begin{figure}[H]
    \centering
    \includegraphics[width=1\linewidth]{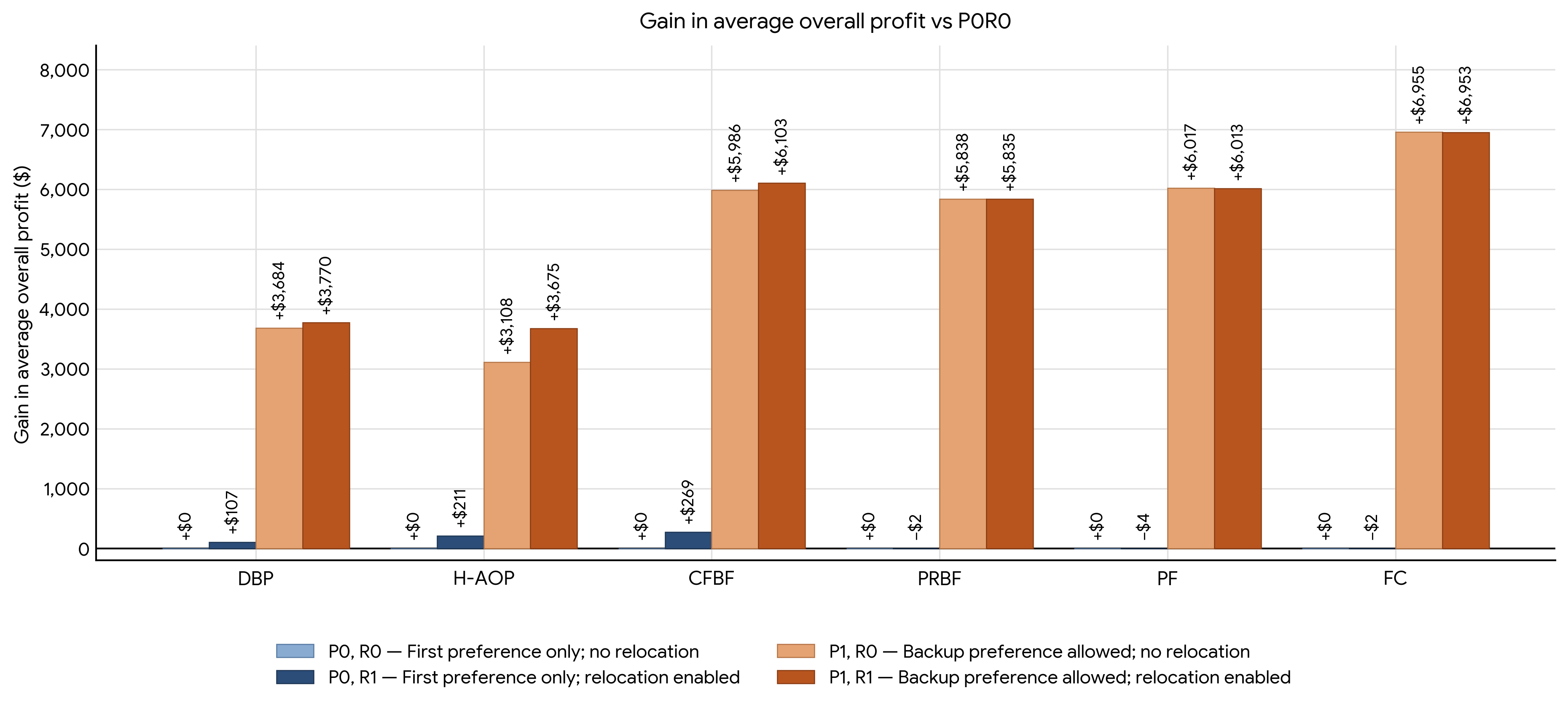}
    \caption{Gain in average profit from backup placement and relocation, relative to $P_0R_0$.}
    \label{fig:sens_P_and_R_figure1}
\end{figure}

\subsection{Paired Statistical Comparison of DBP and H-AOP}
\label{app:paired_test_dbp_haop}

Because DBP and H-AOP were evaluated using common random numbers within each
replication, their profits were compared using a paired $t$-test. Let
$D_r=\Pi_r^{\mathrm{DBP}}-\Pi_r^{\mathrm{H\text{-}AOP}}$ denote the profit
difference in replication $r$. We test
\begin{align}
H_0:\mathbb{E}[D_r]\leq 0
\qquad \text{against} \qquad
H_1:\mathbb{E}[D_r]>0.
\end{align}

\begin{table}[htbp]
\centering
\caption{Paired profit comparison between DBP and H-AOP}
\label{tab:paired_test_dbp_haop}
\footnotesize
\renewcommand{\arraystretch}{1.0}
\setlength{\tabcolsep}{6pt}
\begin{tabular}{lr}
\toprule
\textbf{Statistic} & \textbf{Result} \\
\midrule
Number of paired replications & 42 \\
Mean DBP profit & $\$4{,}758{,}519.78$ \\
Mean H-AOP profit & $\$4{,}730{,}110.81$ \\
Mean paired difference, DBP minus H-AOP & $\$28{,}408.97$ \\
Relative profit difference & $0.60\%$ \\
Standard deviation of paired differences & $\$7{,}871.73$ \\
Standard error of paired difference & $\$1{,}214.63$ \\
95\% confidence interval for paired difference
& $[\$25{,}955.97,\ \$30{,}861.98]$ \\
Paired $t$-statistic & $23.39$ \\
Degrees of freedom & 41 \\
One-sided $p$-value & $1.25\times 10^{-25}$ \\
Two-sided $p$-value & $2.49\times 10^{-25}$ \\
Replications in which DBP has higher profit & 42 of 42 \\
\bottomrule
\end{tabular}

\begin{minipage}{0.94\linewidth}
\vspace{1.5mm}
\footnotesize
\textit{Notes:} The test is based on replication-level paired differences
under common random numbers. The reported confidence interval is the
two-sided 95\% confidence interval for the mean paired difference.
\end{minipage}
\end{table}

The null hypothesis is rejected at any conventional significance level. DBP produces a higher profit than H-AOP in all 42 matched replications. Although the $0.60\%$ average advantage is modest, the paired design provides high precision because both policies face the same stochastic realizations within each replication.

\subsection{Lookahead Horizon of DBP}
\label{app:lookahead}

Table~\ref{tab:lookahead} compares lookahead horizons between 1 and 15 periods in the small base instance, using the same 30 replications throughout. Because short horizons cannot anticipate all placement deadlines, we also vary the drop penalty from its base value of 140\% of revenue to 200\% and 300\%, and DBP is re-solved under each value.

Horizons of one and two periods earn slightly more profit than $H=5$ only under the base penalty. They accept orders that are later dropped: more than 2\% of accepted orders are lost, compared with 0.16\% for $H=5$. This advantage disappears when drops are more costly. With a penalty of 200\%, both horizons earn less than $H=5$, and with a penalty of 300\%, the loss reaches 2.16\% for $H=1$. Among the horizons that do not exceed the longest deadline, $H=5$ is the most profitable under both higher penalties and has the lowest drop rate in all three cases.

Horizons beyond five periods increase profit further, but the gain is at most 0.71\% under any penalty, while the computational time at $H=15$ is more than three times as large. We therefore use $H=5$, the shortest horizon that covers every placement deadline.

\begin{table}[htbp]
\centering
\scriptsize
\setlength{\tabcolsep}{3.2pt}
\begin{threeparttable}
\caption{DBP performance by lookahead horizon and drop penalty (30 replications)}
\label{tab:lookahead}
\begin{tabular}{c r r r r r r r r r}
\toprule
& \multicolumn{3}{c}{Penalty 140\% (base)} & \multicolumn{2}{c}{Penalty 200\%} & \multicolumn{2}{c}{Penalty 300\%} & \multicolumn{2}{c}{Computational time} \\
\cmidrule(lr){2-4}\cmidrule(lr){5-6}\cmidrule(lr){7-8}\cmidrule(lr){9-10}
$H$ & Profit (\$) & Diff. (\%) & Drop (\%) & Diff. (\%) & Drop (\%) & Diff. (\%) & Drop (\%) & Period (ms) & Total (min) \\
\midrule
1 & 126,883.63 & $+0.68\pm0.18$ & 2.06 & $-0.79\pm0.19$ & 1.50 & $-2.16\pm0.21$ & 1.44 & 2.0 & 1.0 \\
2 & 126,644.97 & $+0.49\pm0.16$ & 2.48 & $-0.51\pm0.17$ & 1.40 & $-1.29\pm0.22$ & 0.87 & 3.7 & 1.7 \\
3 & 124,992.72 & $-0.82\pm0.18$ & 0.47 & $-0.40\pm0.17$ & 0.32 & $-0.68\pm0.17$ & 0.32 & 5.3 & 2.5 \\
4 & 124,709.54 & $-1.05\pm0.14$ & 0.28 & $-0.46\pm0.15$ & 0.21 & $-0.54\pm0.14$ & 0.20 & 7.0 & 3.3 \\
\textbf{5} & \textbf{126,026.91} & --- & \textbf{0.16} & --- & \textbf{0.13} & --- & \textbf{0.12} & \textbf{8.9} & \textbf{4.1} \\
6 & 126,276.23 & $+0.20\pm0.13$ & 0.16 & $+0.15\pm0.10$ & 0.14 & $+0.16\pm0.12$ & 0.13 & 10.8 & 5.0 \\
7 & 126,330.60 & $+0.24\pm0.10$ & 0.15 & $+0.23\pm0.12$ & 0.14 & $+0.27\pm0.10$ & 0.13 & 12.7 & 5.9 \\
8 & 126,311.05 & $+0.23\pm0.10$ & 0.15 & $+0.24\pm0.10$ & 0.14 & $+0.23\pm0.09$ & 0.13 & 14.8 & 6.9 \\
10 & 126,499.93 & $+0.38\pm0.12$ & 0.14 & $+0.35\pm0.10$ & 0.12 & $+0.37\pm0.10$ & 0.11 & 18.9 & 8.8 \\
12 & 126,698.95 & $+0.53\pm0.16$ & 0.11 & $+0.52\pm0.14$ & 0.11 & $+0.57\pm0.14$ & 0.10 & 23.3 & 10.9 \\
15 & 126,839.72 & $+0.64\pm0.14$ & 0.10 & $+0.70\pm0.13$ & 0.10 & $+0.71\pm0.10$ & 0.10 & 30.0 & 14.0 \\
\bottomrule
\end{tabular}
\begin{tablenotes}
\footnotesize
\item \textit{Notes:} ``Diff.'' is the average profit difference from $H=5$ under the same penalty, paired by replication, with 95\% confidence half-widths. ``Drop'' is the post-acceptance drop rate. Time per period is the median of three timing runs of 300 periods under the base penalty. Total time is estimated by multiplying it by the 30,000 evaluated periods, for sequential execution and excluding warm-up.
\end{tablenotes}
\end{threeparttable}
\end{table}

\end{document}